\documentclass{amsart}
\usepackage{amsmath}
\usepackage{amssymb}
\usepackage{amscd}
\usepackage{multicol}
\usepackage{tikz}
\IfFileExists{ot2enc.def}{\usepackage[OT2,T1]{fontenc}}{\usepackage[T1]{fontenc}}
\usepackage{mathrsfs}
\usepackage{comment} 
\IfFileExists{stmaryrd.sty}{\usepackage{stmaryrd}}{%
  \providecommand{\llbracket}{\mathopen{[\![}}%
  \providecommand{\rrbracket}{\mathclose{]\!]}}%
}
\usepackage[all]{xy}
\usepackage{longtable}
\usepackage{multirow,bigdelim}
\usepackage{amsthm}
\usepackage{mathrsfs}
\usepackage{bm}
\usepackage{color}
\usepackage{manfnt}
\usepackage{indentfirst}%

\IfFileExists{autobreak.sty}{\usepackage{autobreak}}{}
\usetikzlibrary{arrows.meta} 
\usepackage{mathtools}
\mathtoolsset{showonlyrefs=true}%
\allowdisplaybreaks[4]
\newcommand{\D}{\partial}

\newcommand{\ol}{\overline}

 \DeclareMathOperator{\GL}{GL}
\DeclareMathOperator{\Mat}{Mat} 
 
 \DeclareMathOperator{\Gal}{Gal}

\DeclareMathOperator{\trdeg}{tr\text{.}deg} 
  
\DeclareMathOperator{\Li}{Li}

\DeclareMathOperator{\ord}{ord}

\title[On polygamma functions in positive characteristic]{On polygamma functions in positive characteristic}
\author{Ryotaro Harada}
		\address{{
                Tokyo University of Science,
                Assistant Professor's Office (3), 15th Floor, Building No.1, Kagurazaka 1-3, Shinjuku-ku, Tokyo, 162-8601 
                }}
			\email{{r-harada@rs.tus.ac.jp}}
\date{December 7, 2026}

\newtheorem{thm}{Theorem}[section]
\newtheorem{lem}[thm]{Lemma}
\newtheorem{cor}[thm]{Corollary}
\newtheorem{prop}[thm]{Proposition}
\theoremstyle{remark}
        
\theoremstyle{definition}
\newtheorem{defn}[thm]{Definition}
\newtheorem{rem}[thm]{Remark}

\newtheorem{eg}[thm]{Example}       
    
\newtheorem{q}[thm]{Question}

\begin{document}

\begin{abstract}
In this paper, by using hyperderivatives, we introduce and study positive characteristic analogues of the polygamma functions associated with Pellarin's gamma function, the Carlitz--Goss gamma function, and its deformation.
We derive explicit series expansions and analogues of the translation, reflection, and multiplication formulae, and express certain special values as ratios of periods of Anderson $t$-motives. Applying hypertranscendence results of Maurischat (\cite{M18}) and of the author and Matsuzuki (\cite{HM26}), we establish algebraic independence results for certain special values of Pellarin type polygamma functions and corresponding results for Carlitz--Goss type polygamma functions. As a consequence, we show that the Frobenius $p$th power relations generate all algebraic relations among the Kochubei zeta values. We also introduce arithmetic polygamma functions and prove the algebraic independence of their special values using the corresponding results for Carlitz--Goss type polygamma values. 
\end{abstract}

\maketitle
\tableofcontents
\section{Introduction}
\subsection{Background on positive characteristic}

Let $A:=\mathbb{F}_q[\theta]$ be the polynomial ring in the variable $\theta$
over the finite field $\mathbb{F}_q$, let $k:=\mathbb{F}_q(\theta)$ be its
fraction field, and let $A_{+}$ denote the set of monic polynomials in $A$.
Let $k_{\infty}$ be the completion of $k$ at the infinite place $\infty$,
and let $\mathbb{C}_{\infty}$ be the completion of a fixed algebraic closure
$\overline{k_{\infty}}$ of $k_{\infty}$. Let $\overline{k}$ denote the
algebraic closure of $k$ in $\mathbb{C}_{\infty}$.
In this paper, we introduce positive characteristic analogues of the
classical polygamma functions and study their fundamental properties.

Let us first briefly recall positive characteristic analogues of the gamma
function.
\subsubsection{{The Carlitz--Goss analogue of the gamma function}}
In \cite{Ca35}, Carlitz {regarded} $\prod_{j=0}^{i-1}(\theta^{q^i}-\theta^{q^j})$ {as} a positive characteristic analogue of the factorial $(q^i)!$. This point of view {was} inspired by his series {expansion of the Carlitz exponential function}. {He then defined analogues of gamma values at positive integers as follows.} Let
\[
  s=\sum_{i\geq 0}s_iq^i\in\mathbb{N},
  \qquad 0\leq s_i\leq q-1,
\]
be the base-$q$ expansion of $s$. The \textit{Carlitz gamma value} at $s+1$
is defined by
\[
  \Gamma_C(s+1)
  :=\prod_i\left(\prod_{j=0}^{i-1}
  (\theta^{q^i}-\theta^{q^j})\right)^{s_i}
  \in A_+.
\]
In 1980, Goss \cite{G80} extended the Carlitz gamma values to a function {on} $\mathbb{Z}_p$,
now called the \textit{Carlitz--Goss gamma function} (also known as {the} {\it arithmetic gamma function}). For
\[
  s=\sum_{i\geq 0}s_iq^i\in\mathbb{Z}_p,
  \qquad 0\leq s_i\leq q-1,
\]
it is defined by
\[
  \Gamma_{CG}(s+1)
  :=\prod_i\left(\prod_{j=0}^{i-1}
  \left(1-\frac{\theta^{q^j}}{\theta^{q^i}}\right)\right)^{s_i}
  \in k_{\infty}.
\]
We refer to the values $\Gamma_{CG}(s+1)$ with
$s\in\mathbb{Z}_p\cap\mathbb{Q}$ as the \textit{Carlitz--Goss gamma values}.
For $s\in\mathbb{N}$, the Carlitz--Goss gamma value $\Gamma_{CG}(s+1)$ is
essentially the same as the Carlitz gamma value $\Gamma_{C}(s+1)$.


Thakur (\cite{T96}), Allouche (\cite{Al96}) and Mend\`es France--Yao (\cite{MY97}) proved transcendence results for
Carlitz--Goss gamma values and monomials in these values using
automata-theoretic methods.
Furthermore, Chang, Papanikolas, Thakur, and Yu (\cite{CPTY10}) established algebraic
independence results for Carlitz--Goss gamma values. Their proof is based on
a $t$-motivic interpretation of quotients of Carlitz--Goss gamma values and
a computation of the dimension of the associated $t$-motivic Galois group.
More recently, the author and Matsuzuki (\cite{HM26}) established algebraic independence
results involving Carlitz--Goss gamma values, Thakur multizeta values, and
hyperderivatives of their deformation series.

\subsubsection{Pellarin's analogue of {the} gamma function}

Another analogue of the gamma function was introduced and studied by
Pellarin \cite{Pe12}.  Let $\chi_t:A\longrightarrow\mathbb F_q[t]$ be
the evaluation homomorphism $a(\theta)\mapsto a(t)$, and put
$L(\chi_t,1)=\sum_{a\in A_+}\chi_t(a)/a$, initially on its disk of convergence.
Pellarin proved the following identity, which also gives its entire continuation.
\begin{thm}[Pellarin \cite{Pe12}]
\begin{align}\label{thm:pellarin identity of l-series}
 L(\chi_t,1)=
 \frac{\displaystyle\prod_{i\ge1}(1-t/\theta^{q^i})}{\displaystyle\prod_{i\ge1}(1-\theta/\theta^{q^i})}.
\end{align}
\end{thm}

One can compare this to the functional equation of {the} Riemann zeta function:
\begin{align}\label{classical fcn eqn of zeta}
\zeta(s)=\pi^{s-\frac{1}{2}}\frac{\Gamma\!\left(\frac{1-s}{2}\right)}{\Gamma\!\left(\frac{s}{2}\right)}\zeta(1-s).
\end{align}

{Although no $L$-series appears on the right-hand side of} \eqref{thm:pellarin identity of l-series}, {this identity still has similarities with} \eqref{classical fcn eqn of zeta}.
Indeed, by the classical identity \eqref{classical fcn eqn of zeta}, poles of {the} gamma function $\Gamma(s/2)$ give {zeros of the} Riemann zeta function. 
On the other hand, by {Pellarin's} identity \eqref{thm:pellarin identity of l-series}, poles of 
\[
    \prod_{i\ge1}\left(1-\frac{t}{\theta^{q^i}}\right)^{-1}
\]
{yield vanishing Carlitz zeta values}: for example, at $t=\theta^{q^i}$, {the left-hand side} is $\zeta_C(1-q^i)$ while {the right-hand side} is $0$.

Pellarin interpreted $\prod_{i>0}\left(1-\frac{t}{\theta^{q^{i}}}\right)^{-1}$ as an analogue of {the} Euler gamma function and found analogies {involving} functional equations (see Theorem \ref{thm:eq:fcn eqn Pellarin gamma}). 

{We define Pellarin's gamma function as follows} (\cite{Pe12}).
\begin{defn}[cf.\ Pellarin \cite{Pe12}]\label{definition:pellarin gamma function}
For $r\ge1$, set
\[
 \Gamma_{P,r}(t):=\prod_{i\ge1}
 \left(1-\frac{t}{\theta^{q^{ri}}}\right)^{-1}
 \in\mathbb F_q[[t,\theta^{-1}]],
 \qquad \Gamma_P:=\Gamma_{P,1}.
\]
The product defines a meromorphic function of $t$ with poles at
$\theta^{q^{ri}}$ for $i\ge1$.  We call $\Gamma_P$ the
\emph{Pellarin gamma function}.
\end{defn}
The product identities underlying Pellarin's gamma analogy yield translation,
reflection, and multiplication formulae for these functions
(see Theorem~\ref{thm:eq:fcn eqn Pellarin gamma}).

\subsubsection{Analogues of {polygamma functions}}
In this paper, we introduce positive characteristic analogues of the polygamma
functions arising from Pellarin's and Carlitz--Goss' gamma functions.
Classically, the digamma function is the logarithmic derivative of the gamma
function.  We use hyperderivatives to define their analogues.

\begin{defn}[\cite{Ha36}]\label{defnhyperderivative}
For each $n\in\mathbb{Z}_{\geq 0}$, we define the $\mathbb{C}_{\infty}$-linear
operator
\[
  \partial_t^{(n)}:\mathbb{C}_{\infty}((t))
  \longrightarrow \mathbb{C}_{\infty}((t)),
\]
called the \textit{$n$-th hyperderivative} with respect to $t$, by
\begin{align}\label{defHD}
  \partial_t^{(n)}\left(\sum_{i=m}^{\infty}a_it^i\right)
  :=\sum_{i=m}^{\infty}\binom{i}{n}a_it^{i-n},
\end{align}
where $a_i\in\mathbb{C}_{\infty}$ and $\binom{i}{n}$ denotes the generalized
binomial coefficient viewed in $\mathbb{F}_p$. For $0\leq i<n$, we use the
convention $\binom{i}{n}=0$. If there is no confusion, we write $\D_t^{(1)}=\D_t$.

{For later use}, we recall another definition of $\D_t^{(n)}$.
Following \cite[{pp.\ 819--820}]{M18},
let \(X\) be a formal variable independent of \(t\), and consider the
\(\mathbb{C}_\infty\)-algebra homomorphism
\begin{align}\label{defn:operator D}
  \mathcal D\colon \mathbb{C}_\infty[[t]]
  &\longrightarrow \mathbb{C}_\infty[[t]][[X]]\\
 f(t)&\longmapsto f(t+X).
\end{align}
For each \(n\geq 0\), the \(n\)-th hyperdifferential operator
\(\partial_t^{(n)}\) is defined by
\begin{align}\label{defn:hypder as taylor coeff}
  \partial_t^{(n)} f := [X^n]\,\mathcal D(f),
  \qquad
  f(t+X)=\sum_{n\geq 0} \bigl(\partial_t^{(n)}f\bigr)(t)\,X^n,
\end{align}
where \([X^n]\) denotes the coefficient of \(X^n\). In particular,
\(\partial_t^{(0)}f=f\) and \(\partial_t^{(1)}f=df/dt\).

Since \(t+X\) is invertible in \(\mathbb{C}_\infty((t))[[X]]\),
the map \(\mathcal D\) extends to a \(\mathbb{C}_\infty\)-algebra
homomorphism from \(\mathbb{C}_\infty((t))\) to
\(\mathbb{C}_\infty((t))[[X]]\). For a Laurent series
\(f(t)=\sum_{i= m}^{\infty}a_i t^i\), the binomial expansion gives
\[
  \partial_t^{(n)} f(t)
  =\sum_{i= m}^{\infty}\binom{i}{n}a_i t^{i-n}.
\]

Furthermore, we {define} the hyperderivative with respect to $\theta$ {to be} the $\mathbb F_q$-linear operator 
\[
 \partial_\theta^{(n)}:k_\infty\longrightarrow k_\infty,
 \qquad k_\infty=\mathbb F_q((1/\theta)),
\]
{given by}
\[
 \partial_\theta^{(n)}
 \left(\sum_{i=-\infty}^{i_0}a_i\theta^i\right)
 :=
 \sum_{i=-\infty}^{i_0}
 \binom{i}{n}a_i\theta^{i-n}
\]
where $ a_i\in\mathbb F_q$ {and} $i_0\in\mathbb Z$.
We write $\partial_\theta:=\partial_\theta^{(1)}$.

\end{defn}
{Hyperderivatives satisfy the following analogue of the Leibniz rule, called the} \textit{generalized Leibniz rule} (cf. {\cite[\S 1]{B00}, \cite[\S 2.2]{J11}, and \cite[Definition 1.1 and Example 1.4]{M22}}):
\begin{align}\label{Leibniz}
   \partial_t^{(n)}(f_1\cdots f_r)
=\sum_{\substack{j_1+\cdots+j_r=n\\j_1,\ldots,j_r\ge0}}
   \partial_t^{(j_1)}(f_1)\partial_t^{(j_2)}(f_2)\cdots\partial_t^{(j_r)}(f_r)
\end{align}
for $n \geq 0$ and $f_1,\,\dots,\,f_r \in \mathbb{C}_\infty((t))$.
The same generalized Leibniz rule {also holds for}
$\partial_\theta^{(n)}$ on $k_\infty$.
Throughout this paper, $\partial^{(m)}_{x}$ ($x=t, \theta$) denotes a hyperderivative, not an $m$-fold iterate of $\partial_x$.

We now define the Pellarin type polygamma functions.

\begin{defn}
For $r\ge1$ and $m\ge0$, define
\[
 \psi_{P,r}(t):=\frac{\partial_t\Gamma_{P,r}(t)}{\Gamma_{P,r}(t)}\in \mathbb{T},
 \qquad
 \psi_{P,r}^{m}(t):=\partial_t^{(m)}\psi_{P,r}(t)\in \mathbb{T}.
\]
We write $\psi_P(t):=\psi_{P,1}(t)$ and $\psi_P^m(t):=\psi_{P,1}^m(t)$.
We call $\psi_P(t)$ the {\it Pellarin type digamma function} and $\psi_P^m(t)$ the {\it Pellarin type polygamma {function}}.
\end{defn}

Here, $\mathbb{T}$ is the subring of $\mathbb{C}_{\infty}\llbracket t \rrbracket$ {consisting of power series convergent on the closed unit disk} $|t|_{\infty}\leq 1$. 

{Like} $\Gamma_{P}(t)$, {the} Pellarin type polygamma functions also satisfy {analogues of the translation, reflection, and multiplication formulae for classical polygamma functions}.

\begin{thm}[Theorem~\ref{eq:fcn eqn Pellarin type polygamma}]
For $m\ge0$ and $r\ge1$, the following identities hold as meromorphic functions:
\begin{align*}
 \psi_P^m(t)&=\frac1{(\theta^q-t)^{m+1}}+(\psi_P^m)^{(1)}(t),\\
 \sum_{\lambda\in\mathbb F_q^\times}\lambda^{m+1}\psi_P^m(\lambda t)
 &=\sum_{\lambda\in\mathbb F_q^\times}\sum_{i\ge1}
       \frac1{(\lambda\theta^{q^i}-t)^{m+1}},\\
 \psi_P^m(t)&=\sum_{a=0}^{r-1}(\psi_{P,r}^m)^{(-a)}(t).
\end{align*}
\end{thm}

The Pellarin type polygamma functions admit the following series expansion.
\begin{prop}[Proposition~\ref{prop:series exp pellarin polygamma}]
\begin{align}\label{intro:series exp of polygamma}
  \psi_{P}^{m}(t)
  =\sum_{i>0}\frac{1}{(\theta^{q^{i}}-t)^{m+1}}.
\end{align}
\end{prop}

This series expansion shows that the Pellarin type polygamma functions
specialize to {positive characteristic analogues of Riemann zeta values} introduced
by Kochubei \cite{K05}. For $n\in\mathbb{N}$, he defined
\[
  \zeta_K(n)
  :=\sum_{i\geq 1}\frac{1}{(\theta^{q^i}-\theta)^n}
  \in k_{\infty}.
\]
We refer to these values as the \textit{Kochubei zeta values}.

Kochubei originally introduced these analogues of the Riemann zeta values
via
\[
  \zeta_K(\theta^{-n}):=Li_{K,n}(1);
\]
throughout this paper, we denote the value $\zeta_K(\theta^{-n})$ by $\zeta_K(n)$.
The \textit{Kochubei polylogarithms}, introduced and studied by Kochubei \cite{K05}, are defined by
\[
  Li_{K,n}(z)
  :=\sum_{i\geq 1}\frac{z^{q^i}}{(\theta^{q^i}-\theta)^n}
  \in\mathbb{C}_{\infty}
\]
for $n\in\mathbb{N}$ and $z\in\mathbb{C}_{\infty}$ satisfying $|z|_{\infty}<q^n$.
Kochubei's construction of {polylogarithms} was motivated by the classical differential equation
\[
  z\frac{d}{dz}Li_n(z)=Li_{n-1}(z).
\]
More precisely, he sought a positive characteristic analogue of the classical polylogarithm
\[
  Li_n(z):=\sum_{m>0}\frac{z^m}{m^{n}}
\]
that satisfies a corresponding differential equation via Carlitz derivatives ({see} \cite{Ca35}, \cite{T95}).

By the series expansion \eqref{intro:series exp of polygamma}, Kochubei zeta values arise as special values of the Pellarin type polygamma functions; namely,
\[
  \psi_{P}^{n}(\theta)=\zeta_K(n+1), \quad n\geq 0.
\]
This identity is analogous to the classical relation between polygamma values and Riemann zeta values:
\begin{align}\label{eqn:classical polygamma and zeta}
  \psi^{(n)}(1)=(-1)^{n+1}n!\,\zeta(n+1),
  \quad n\geq 1.
\end{align}


In \cite{H25}, the author obtained a \(t\)-motivic interpretation of Kochubei zeta values. Although Papanikolas{'} theory relates the transcendence degree of the field generated by Kochubei zeta values over $\ol{k}$ to the dimension of the corresponding $t$-motivic Galois group, determining this dimension requires further manipulation. For Carlitz zeta values (another positive characteristic analogue of Riemann zeta values)
\[
\zeta_C(n):=\sum_{a\in A_+}\frac{1}{a^n}\quad (n\in\mathbb{N}), 
\]
Chang and Yu \cite{CY07} exploited the nontrivial conjugation action of the Carlitz torus on the relevant unipotent kernels. By contrast, the $t$-motives constructed in \cite{H25} for Kochubei zeta values are self-extensions of tensor powers of the Carlitz $t$-motive, and the corresponding conjugation action is trivial. Consequently, the dimension argument used in \cite{CY07} does not apply directly in this setting.



However, the observations {concerning} Pellarin type polygamma functions allow us to apply hypertranscendence results {of} the author and Matsuzuki (\cite{HM26}) to establish algebraic independence results for Pellarin type polygamma values and, {in particular}, Kochubei zeta values as follows:

\begin{thm}[Theorem~\ref{thm:pellarin independence}]
For $n\ge0$ and $\ell\ge1$, the set
\[
 \{\Gamma_{P,j}(\theta):1\le j\le\ell\}
 \ \cup\ 
 \{\psi_{P,j}^{r-1}(\theta):1\le r\le n,\ p\nmid r,\ 1\le j\le\ell\}
\]
is {an} algebraically independent set over $\overline k$.  The field it generates
has transcendence degree $\ell(n-\lfloor n/p\rfloor+1)$.
\end{thm}

\begin{cor}
For $n\in\mathbb{Z}_{>0}$, the field
\[
  \overline{k}\bigl(
    \widetilde{\pi},
    \zeta_K(1),\zeta_K(2),\ldots,\zeta_K(n)
  \bigr)
\]
has {transcendence degree}
\[
  n-\left\lfloor\frac{n}{p}\right\rfloor+1
\]
over $\overline{k}$.
\end{cor}



Inspired by the definition of $\psi_{P,r}^{m}(t)$, we further define another polygamma function in positive characteristic by using the deformation series of {the} Carlitz-Goss gamma function introduced in \cite{HM26}:
for $s=\sum_{i\geq 0}s_iq^i\in\mathbb{Z}_p$ with $0\leq s_i\leq q-1$, let
\begin{align}\label{deformation series of arithmetic gamma}
{\mathcal{G}}(s+1,t):=\prod_i\biggl(\prod_{j=0}^{i-1}\Bigl( 1-\frac{t^{q^j}}{\theta^{q^i}} \Bigr)\biggr)^{s_i}\in \mathbb{T}.
\end{align}

{We then define the corresponding polygamma functions as follows:}
\begin{defn} For $s\in\mathbb{Z}_p$,
    we set 
    \[
        {\psi}_{CG}(s+1, t):=\frac{\D_t(\mathcal{G}(s+1 ,t))}{\mathcal{G}(s+1,t)}\in \mathbb{T}.
    \]
    Then, for $m\in\mathbb{Z}_{\geq 0}$, we set 
    \[
        {\psi}_{CG}^{m}(s+1,t):=\D_t^{(m)}(\psi_{CG}(s+1,t)).
    \]
    We call ${\psi}_{CG}^{m}(s+1, t)$ (resp. ${\psi}_{CG}(s+1, t)$) the {\it $m$-th Carlitz-Goss type polygamma function of index $s+1$} (resp. {\it Carlitz-Goss type digamma function of index $s+1$}).
\end{defn}

{As in the Pellarin type case, we have the following explicit formula for} ${\psi}_{CG}^{m}(s+1,t)$:

\begin{prop}[Proposition~\ref{series expression:C-G polygamma}]
If $s=\sum_{i\ge0}s_iq^i\in\mathbb Z_p$, with $0\le s_i\le q-1$, then
\[
 \psi_{CG}^m(s+1,t)=-\sum_{i\ge1}\frac{s_i}{(\theta^{q^i}-t)^{m+1}}
 \qquad(m\ge0).
\]
\end{prop}
In particular,
\[
 \psi_{CG}^m\left(1+\frac1{1-q},t\right)=-\psi_P^m(t),
 \qquad
 \psi_{CG}^m\left(1+\frac1{1-q},\theta\right)=-\zeta_K(m+1).
\]
By a triangular change of variables from the hyperderivatives of the deformation series ({see} Lemma~\ref{lem:triangular logarithmic derivatives}), we obtain the following algebraic independence result.
\begin{thm}[Theorem~\ref{theorem:trdeg of cg polygamma and hyptran}]
Let $s_j=q^j/(1-q^l)$ for $0\le j<l$.  For $n\ge0$ and $l\ge1$, the set
\[
 \{\mathcal G(1+s_j,\theta):0\le j<l\}
 \ \cup\ 
 \{\psi_{CG}^{r-1}(1+s_j,\theta):1\le r\le n,\ p\nmid r,\ 0\le j<l\}
\]
is algebraically independent over $\overline k$.  {The field it generates over} $\overline k$ has
transcendence degree $l(n-\lfloor n/p\rfloor+1)$.
\end{thm}

We also introduce arithmetic polygamma functions by taking hyperderivatives with respect to $\theta$ of the Carlitz--Goss gamma function.

\begin{defn}\label{def:arithmetic polygamma}
For $s\in\mathbb Z_p$, we define the arithmetic digamma function by
\[
 \psi_a(s+1)
 :=
 \frac{\partial_\theta\Gamma_{CG}(s+1)}
      {\Gamma_{CG}(s+1)}.
\]
For $m\ge0$, we define the $m$-th arithmetic polygamma function by
\[
 \psi_a^m(s+1)
 :=
 \partial_\theta^{(m)}\bigl(\psi_a(s+1)\bigr).
\]
\end{defn}

\subsubsection{Future {problems}}

Our {results on $t$-motivic interpretations and algebraic independence concern the values of Carlitz-Goss type and Pellarin type polygamma functions} only at $t=\theta$. {Extending these results to} $t=\alpha\ (\alpha\in\ol{k})$ {is a problem for future work}. 

{Another object to consider is the third analogue of the gamma function, introduced by} Thakur (\cite{T91}), {namely the} {\it geometric gamma function}, {defined by}
\[
    \Gamma_g(z):=\frac{1}{z}\prod_{a\in A_{+}}\Bigl( 1+\frac{z}{a} \Bigr)^{-1}
\]
{Anderson, Brownawell, and Papanikolas} (\cite{ABP04}) obtained {a} $t$-motivic interpretation of geometric gamma values by {constructing deformation series using Coleman functions and constructing suitable $t$-motives. They also determined the algebraic relations among these gamma values}.

By {using} hyperderivatives with respect to $z$, we can also define a geometric analogue.
\begin{defn}
We set
\[
 \psi_g(z):=\frac{\partial_z\Gamma_g(z)}{\Gamma_g(z)},
 \qquad \psi_g^m(z):=\partial_z^{(m)}\psi_g(z)\quad(m\ge0).
\]
\end{defn}
The logarithmic derivative considered by Thakur satisfies
\[
 \psi_g(z)=-\frac1z-\sum_{a\in A_+}\frac1{a+z}.
\]
Consequently,
\[
 \psi_g^m(z)=(-1)^{m+1}
 \left(\frac1{z^{m+1}}+\sum_{a\in A_+}\frac1{(a+z)^{m+1}}\right).
\]
For the geometric factorial $\Pi_g(z):=z\Gamma_g(z)$, this yields
\[
 \left.\partial_z^{(m)}
   \left(\frac{\partial_z\Pi_g(z)}{\Pi_g(z)}\right)\right|_{z=0}
 =(-1)^{m+1}\zeta_C(m+1)\qquad(m\ge0).
\]
The study of $t$-motivic interpretations and algebraic independence of geometric polygamma values is left for future work.


\subsection{Background on characteristic 0}
%
The study of the polygamma functions originates in the theory of {the} Euler gamma function. The logarithmic
derivative of the gamma function,
\[
  \psi(z)
  :=
  \frac{\Gamma'(z)}{\Gamma(z)}
\]
is called the \emph{digamma function}, while its higher derivatives
\[
  \psi^{(m)}(z)
  :=
  \frac{d^m}{dz^m}\psi(z)
  =
  \frac{d^{m+1}}{dz^{m+1}}\log\Gamma(z),
  \quad (m\geq 1)
\]
are referred to as the \emph{polygamma functions}. An early fundamental result is Gauss's formula for the values of the digamma function at rational arguments \cite{G}. This formula expresses $\psi(a/q)$ in terms of Euler's constant, $\pi$, and logarithms of
algebraic numbers. The recurrence, reflection, and multiplication formulae for the gamma function likewise give corresponding identities for the polygamma functions {by taking logarithmic derivatives and then differentiating further}.

A connection with zeta functions is provided by the identity
\[
  \psi^{(m)}(z)
  =
  (-1)^{m+1}m!\,\zeta(m+1,z),
  \quad (m\geq 1)
\]
where $\zeta(s,z)$ denotes the Hurwitz zeta function
\cite{Hu}. Thus, the study of polygamma values is
essentially equivalent to that of Hurwitz zeta values at positive integers. In particular, when $z\in\mathbb{Q}$, finite Fourier transformations relate these values to Dirichlet $L$-values and polylogarithms evaluated at roots of unity. This viewpoint has led to explicit evaluations of polygamma functions at rational arguments and has placed their arithmetic properties within the broader theory of special values of zeta and $L$-functions.

The arithmetic nature of these values, however, remains largely mysterious. At $z=1$, one has
\begin{align}\label{intro:reln polygamma and zeta}
  \psi^{(m)}(1)
  =
  (-1)^{m+1}m!\,\zeta(m+1) \quad (m\geq 1).
\end{align}
Consequently, polygamma values of odd order at $1$ are nonzero rational multiples of even powers of $\pi$, and are therefore transcendental.
By contrast, values of even order are proportional to odd zeta values:
\[
  \psi^{(2r)}(1)=-(2r)!\,\zeta(2r+1)\quad (r\geq 1).
\]
Ap\'{e}ry's theorem on the irrationality of $\zeta(3)$
\cite{Ap79}, for example, implies the irrationality of
\[
  \psi^{(2)}(1)=-2\zeta(3).
\]
More generally, the results of Ball and Rivoal, together with subsequent refinements, imply that infinitely many even-order polygamma values at
$1$ are irrational \cite{BR01}. Nevertheless, the irrationality of an individual value such as $\zeta(5)$, and hence that of $\psi^{(4)}(1)$, is still unknown. Moreover, no odd zeta value is currently known to be transcendental.

\subsection{Organization}
This paper is organized as follows. In Section 2, we recall {basic notation} in function field arithmetic. In Section 3, we 
{derive explicit formulae and functional equations for polygamma functions of Pellarin type and Carlitz-Goss type. We also discuss the corresponding properties of arithmetic polygamma functions}. In Section 4, we study $t$-motivic interpretations of the special values of Pellarin type polygamma functions and Carlitz-Goss type polygamma functions. 
In {Section} 5, we determine the transcendence degree of the field generated by Pellarin type polygamma values and Carlitz-Goss type polygamma values with restricted indices by relating them to hyperderivatives of $\Omega_l$ (see \eqref{definition:Omega_l}). In Section 6, {the appendix}, we determine the dimension of the $t$-motivic Galois group by using Papanikolas' theory (\cite{P08}) and the transcendence degree given in Section 5.

\section{Preliminaries}\label{preliminaries}
\subsection{{Notation}}
\label{No}
We use the following {notation}.

\begin{itemize}
\setlength{\leftskip}{1.0cm}
\item[$\mathbb{N}=$] the set of positive integers.
\item[$q=$] a power of a prime number $p$.  
\item[$\mathbb{F}_q=$] a finite field with $q$ elements.
\item[$\theta$, $t=$] independent variables.
\item[{$[i]=$}] $\theta^{q^i}-\theta$ for $i\ge1$.
\item[$A=$] the polynomial ring $\mathbb{F}_q[\theta]$.
\item[$A_{+}=$] the set of monic polynomials in $A$.
\item[$k=$] the rational function field $\mathbb{F}_q(\theta)$.
{
\item[$\overline{k}=$] an algebraic closure of $k$ in $\mathbb{C}_{\infty}$.
}
\item[$k_{\infty}=$] the completion of $k$ at $\infty$, $\mathbb F_q((1/\theta))$.

\item[$\overline{k_{\infty}}=$] a fixed algebraic closure of $k_{\infty}$.
\item[$\mathbb{C}_{\infty}=$] the completion of $\overline{k_{\infty}}$ at the infinite place $\infty$.
\item[$k^{\rm sep}=$] a fixed separable closure of $k$ in $\overline{k}$.
\item[$|\cdot|_{\infty}=$] a fixed absolute value {on} the completed field $\mathbb{C}_{\infty}$ so that $|\theta|_{\infty}=q$.
\item[$\mathbb{T}=$] the Tate algebra over $\mathbb{C}_{\infty}$, which is the subring of $\mathbb{C}_{\infty}\llbracket t \rrbracket$ consisting of power series convergent on the closed unit disc $|t|_{\infty}\leq 1$.
\item[$\mathbb{L}=$] the fraction field of $\mathbb{T}$.
\item[$\mathbb{E}=$] $\{\sum_{i=0}^{\infty}a_it^i\in\mathbb{C}_{\infty}\llbracket t \rrbracket\mid \lim_{i\to\infty}|a_i|_\infty^{1/i}=0,~[k_\infty(a_0,a_1,\dots):k_\infty]<\infty\}.$
\end{itemize}
For $n\in\mathbb{Z}$, we consider the {following} automorphism of the Laurent series field $\mathbb{C}_{\infty}((t))$, {called the $n$-th Frobenius twist}:
\begin{align}\label{Frobenius twisting}
\mathbb{C}_{\infty}((t))&\rightarrow \mathbb{C}_{\infty}((t))\\
		f:=\sum_i a_it^i&\mapsto f^{(n)}:=\sum_i a_i^{q^n}t^i.
\end{align}



\section{Fundamental properties of polygamma {functions} in positive characteristic}

In this section and {the next}, we discuss explicit formulae, functional equations, and $t$-motivic interpretations of {Carlitz-Goss type, Pellarin type, and arithmetic polygamma functions}.

\subsection{Explicit formula for Pellarin type polygamma functions}



\begin{prop}\label{prop:series exp pellarin polygamma}
For $r\ge1$ and $m\ge0$,
\[
 \psi_{P,r}^m(t)=\sum_{i\ge1}\frac1{(\theta^{q^{ri}}-t)^{m+1}}.
\]
In particular{,} this gives the asserted expansion of $\psi_P^m$ when $r=1$.
\end{prop}

\begin{proof}
By the generalized Leibniz rule \eqref{Leibniz}, we have
\begin{align}
    \frac{\D_t(\Gamma_{P,r}(t))}{\Gamma_{P,r}(t)}&=\frac{\D_t(\prod_{i>0}\left(1-\frac{t}{\theta^{q^{ri}}}\right)^{-1})}{\prod_{i>0}\left(1-\frac{t}{\theta^{q^{ri}}}\right)^{-1}}
    =\frac{\sum_{i>0}\D_t\left(\left(1-\frac{t}{\theta^{q^{ri}}}\right)^{-1}\right)\prod_{\substack{j>0\\j\neq i}}\left(1-\frac{t}{\theta^{q^{rj}}}\right)^{-1}}{\prod_{i>0}\left(1-\frac{t}{\theta^{q^{ri}}}\right)^{-1}}\\
    &=\sum_{i>0}\frac{\D_t\left(\left(1-\frac{t}{\theta^{q^{ri}}}\right)^{-1}\right)}{\left(1-\frac{t}{\theta^{q^{ri}}}\right)^{-1}}
    =\sum_{i>0}\frac{
    \D_t\left((\theta^{q^{ri}}-t)^{-1}\right)}{\left(\theta^{q^{ri}}-t\right)^{-1}}
\end{align}

By using the equation \eqref{defn:hypder as taylor coeff}, {we compute the hyperderivatives in the numerator by expanding} in the auxiliary variable $X$:
\begin{align*}
 \frac1{(\theta^{q^{ri}}-(t+X))^d}
 &=\frac1{(\theta^{q^{ri}}-t)^d}\left(1-\frac{X}{\theta^{q^{ri}}-t}\right)^{-d}\\
 &=\sum_{m\ge0}\binom{d+m-1}{m}
                      \frac{X^m}{(\theta^{q^{ri}}-t)^{d+m}}.
\end{align*}
By {the alternative definition of} hyperderivatives recalled in \eqref{defn:hypder as taylor coeff}, this proves
\begin{equation}\label{equation:hyperderivative kochubei term}
 \partial_t^{(m)}\frac1{(\theta^{q^{ri}}-t)^d}
       =\binom{d+m-1}{m}\frac1{(\theta^{q^{ri}}-t)^{d+m}}.
\end{equation}
Thus, by using \eqref{equation:hyperderivative kochubei term} {with} $m=d=1$, we obtain 
\[
    \frac{\D_t(\Gamma_{P,r}(t))}{\Gamma_{P,r}(t)}=\sum_{i>0}\frac{1}{\theta^{q^{ri}}-t}.
\]

Therefore, applying \eqref{equation:hyperderivative kochubei term} {with} $d=1$ to $\psi_{P,r}^m(t)$, we obtain the desired formula:
\[
 \psi_{P,r}^m(t)=\sum_{i\ge1}\D_t^{(m)}\left(\frac{1}{\theta^{q^{ri}}-t}\right)=\sum_{i\ge1}\frac1{(\theta^{q^{ri}}-t)^{m+1}}.
\]

\end{proof}

\begin{rem}
 By the above explicit formula, $\psi_{P}^{m}(t)$ {specializes to} $\zeta_K(m+1)$:
    \begin{align}\label{rem:deform K-zeta}
    \psi_{P}^{m}(\theta)=\sum_{i>0}\frac{1}{(\theta^{q^i}-\theta)^{m+1}}      
    \end{align}
\end{rem}

\subsection{Functional equations for Pellarin type polygamma functions}

\begin{thm}[\cite{Pe12}]\label{thm:eq:fcn eqn Pellarin gamma}
For $r\ge1$, the following identities hold as meromorphic functions:
\begin{align}
 \Gamma_P^{(1)}(t)&=(1-t/\theta^q)\Gamma_P(t),
       \label{eq:pellarin translation}\hspace{1cm}\text{(translation formula)}\\
 \prod_{\lambda\in\mathbb F_q^\times}\Gamma_P(\lambda t)^{-1}
   &=\prod_{i\ge1}\left(1-\frac{t^{q-1}}{\theta^{(q-1)q^i}}\right),
       \label{eq:pellarin reflection}\hspace{1cm}\text{(reflection formula)}\\
 \Gamma_P(t)&=\prod_{a=0}^{r-1}\Gamma_{P,r}^{(-a)}(t).
       \label{eq:pellarin multiplication}\hspace{1cm}\text{(multiplication formula)}
\end{align}
\end{thm}
These identities provide analogues of the classical formulae
\begin{align*}
 \Gamma(z+1)&=z\Gamma(z),\\
 \prod_{\lambda\in\mathbb Z^\times}\Gamma(\lambda z)^{-1}
   &=-z^2\prod_{n\ge1}(1-z^2/n^2),\\
 \Gamma(z)&=(2\pi)^{(1-r)/2}r^{z-1/2}
     \prod_{a=0}^{r-1}\Gamma\left(\frac{z+a}{r}\right).
\end{align*}

The formulae in Theorem \ref{thm:eq:fcn eqn Pellarin gamma}{, together with hyperdifferentiation,} enable us to obtain the following functional equations for Pellarin type polygamma functions: 
\begin{thm}\label{eq:fcn eqn Pellarin type polygamma}
For $m\ge0$ and $r\ge1$, we have
\begin{align}
 \psi_P^m(t)&=\frac{1}{(\theta^q-t)^{m+1}}+(\psi_P^m)^{(1)}(t),
       \label{eq:translation pellarin poly}\\
       &\hspace{0cm} \text{(Pellarin type polygamma translation formula)}\\
 \sum_{\lambda\in\mathbb F_q^\times}\lambda^{m+1}\psi_P^m(\lambda t)
   &=\sum_{\lambda\in\mathbb F_q^\times}\sum_{i\ge1}
        \frac1{(\lambda\theta^{q^i}-t)^{m+1}},
       \label{eq:reflection pellarin poly}\\
       &\hspace{0cm} \text{(Pellarin type polygamma reflection formula)}\\
 \psi_P^m(t)&=\sum_{a=0}^{r-1}(\psi_{P,r}^m)^{(-a)}(t).
       \label{eq:multiplication pellarin poly}\\
       &\hspace{0cm} \text{(Pellarin type polygamma multiplication formula)}
\end{align}
\end{thm}
\begin{proof}
We first note explicitly that $\D_t$ commutes with Frobenius twisting \eqref{Frobenius twisting}.  Indeed, for
$f(t)=\sum_{v\ge0}c_vt^v$ and an integer $a$,
\[
 \partial_t^{(m)}(f(t)^{(a)})
 =\sum_{v\ge m}\binom vm c_v^{q^a}t^{v-m}
 =\left(\partial_t^{(m)}f(t)\right)^{(a)},
\]
because $\binom vm$ belongs to $\mathbb{F}_q$. 

Taking the logarithmic derivative using $\D_t$ {of}
$\Gamma_P^{(1)}(t)=(1-t/\theta^q)\Gamma_P(t)$ gives
\begin{align*}
 (\psi_P)^{(1)}(t)
 &=\frac{\partial_t\Gamma_P^{(1)}(t)}{\Gamma_P^{(1)}(t)}=\frac{-1/\theta^q}{1-t/\theta^q}
       +\frac{\partial_t\Gamma_P(t)}{\Gamma_P(t)}=-\frac1{\theta^q-t}+\psi_P(t).
\end{align*}
Applying $\partial_t^{(m)}$ and using
\eqref{equation:hyperderivative kochubei term} with $d=1$, we obtain
\[
 (\psi_P^m)^{(1)}(t)
       =-\frac1{(\theta^q-t)^{m+1}}+\psi_P^m(t).
\]
Rearranging this equation proves \eqref{eq:translation pellarin poly}.

For the reflection {formula}, apply Proposition~\ref{prop:series exp pellarin polygamma}
at $\lambda t$, where $\lambda\in\mathbb F_q^\times$:
\begin{align*}
 \lambda^{m+1}\psi_P^m(\lambda t)=\sum_{i\ge1}\frac{\lambda^{m+1}}{(\theta^{q^i}-\lambda t)^{m+1}}
 =\sum_{i\ge1}\frac1{(\lambda^{-1}\theta^{q^i}-t)^{m+1}}.
\end{align*}
Therefore
\begin{align*}
 \sum_{\lambda\in\mathbb F_q^\times}\lambda^{m+1}\psi_P^m(\lambda t)
 &=\sum_{\lambda\in\mathbb F_q^\times}\sum_{i\ge1}
             \frac1{(\lambda^{-1}\theta^{q^i}-t)^{m+1}}=\sum_{\mu\in\mathbb F_q^\times}\sum_{i\ge1}
             \frac1{(\mu\theta^{q^i}-t)^{m+1}},
\end{align*}
where the last equality uses the bijection $\mu=\lambda^{-1}$.
This is \eqref{eq:reflection pellarin poly}.

Finally, {taking the logarithmic derivative using} $\D_t$ {of}
$\Gamma_P=\prod_{a=0}^{r-1}\Gamma_{P,r}^{(-a)}$ {gives}:
\begin{align*}
 \psi_P(t)
 &=\sum_{a=0}^{r-1}
      \frac{\partial_t\Gamma_{P,r}^{(-a)}(t)}{\Gamma_{P,r}^{(-a)}(t)}=\sum_{a=0}^{r-1}(\psi_{P,r})^{(-a)}(t).
\end{align*}
Apply $\partial_t^{(m)}$ and commute it with the twists to get
\[
 \psi_P^m(t)=\sum_{a=0}^{r-1}(\psi_{P,r}^m)^{(-a)}(t),
\]
which proves \eqref{eq:multiplication pellarin poly}.
\end{proof}


\subsection{Explicit formula for Carlitz-Goss type polygamma {functions}}


\begin{prop}\label{series expression:C-G polygamma}
For $s=\sum_{i\ge0}s_iq^i\in\mathbb Z_p$, with $0\le s_i\le q-1$, and $m\ge0$,
\[
 \psi_{CG}^m(s+1,t)=-\sum_{i\ge1}\frac{s_i}{(\theta^{q^i}-t)^{m+1}}.
\]
\end{prop}
\begin{proof}
Set $F_0(t)=1$ and, for $i\ge1$, set
\[
 F_i(t)=\prod_{j=0}^{i-1}\left(1-\frac{t^{q^j}}{\theta^{q^i}}\right).
\]
Then $\mathcal G(s+1,t)=\prod_{i\ge0}F_i(t)^{s_i}$.
We compute the logarithmic derivative before taking $m$th hyperderivatives. The generalized Leibniz rule gives
\[
 \frac{\partial_tF_i(t)}{F_i(t)}
 =\sum_{j=0}^{i-1}
   \frac{\partial_t(1-t^{q^j}/\theta^{q^i})}
        {1-t^{q^j}/\theta^{q^i}}.
\]
For $j\ge1$, the corresponding summand is $0$ since $\partial_t(t^{q^j})=0$. For $j=0$ the corresponding summand is
\[
 \frac{-\theta^{-q^i}}{1-t/\theta^{q^i}}
       =-\frac1{\theta^{q^i}-t}.
\]
It follows, also when $s_i=0$, that
\[
 \frac{\partial_t(F_i(t)^{s_i})}{F_i(t)^{s_i}}
       =s_i\frac{\partial_tF_i(t)}{F_i(t)}
       =-\frac{s_i}{\theta^{q^i}-t}.
\]
For the infinite product we obtain
\[
 \frac{\partial_t\prod_{i\geq 0}F_i(t)^{s_i}}
      {\prod_{i\geq 0}F_i(t)^{s_i}}
       =-\sum_{i\geq 1}\frac{s_i}{\theta^{q^i}-t}.
\]
We therefore conclude that
\[
 \psi_{CG}(s+1,t)
 =\frac{\partial_t\mathcal G(s+1,t)}{\mathcal G(s+1,t)}
 =-\sum_{i\ge1}\frac{s_i}{\theta^{q^i}-t}.
\]
Using \eqref{equation:hyperderivative kochubei term} with $d=1$ now gives
\begin{align*}
 \psi_{CG}^m(s+1,t)
 &=\partial_t^{(m)}\left(-\sum_{i\ge1}
                           \frac{s_i}{\theta^{q^i}-t}\right)=-\sum_{i\ge1}\frac{s_i}{(\theta^{q^i}-t)^{m+1}}.
\end{align*}
\end{proof}
\begin{rem}
Since $1/(1-q)=\sum_{i\ge0}q^i$, we obtain
\begin{equation}\label{equation:polygamma and kochubei polylog}
 \psi_{CG}^m\left(1+\frac1{1-q},\theta\right)=-\zeta_K(m+1).
\end{equation}
The relation with Kochubei polylogarithms at $\theta$ is instead
\begin{equation}\label{eq:kochubei polylog theta}
 \Li_{K,n}(\theta)=\zeta_K(n-1)+\theta\zeta_K(n)\qquad(n\ge2),
\end{equation}
obtained by writing $\theta^{q^i}=[i]+\theta$.
\end{rem}

\subsection{Functional equations for Carlitz-Goss type polygamma functions}

First we recall the functional equations for Carlitz-Goss gamma functions, which {were} obtained by Thakur (cf.\ \cite[Section 2]{T91}).
\begin{thm}\label{thm:arith gamma fcn equations}
Write $q=p^e$.  For $s\in\mathbb Z_p\setminus\{0\}$, put
$r=\operatorname{ord}_q(s):=\lfloor\operatorname{ord}_p(s)/e\rfloor$.
Then
\begin{align}\label{eq:translation}
 \Gamma_{CG}(s)&=\left(\prod_{i=1}^{r}\frac{\theta^{q^i}}{[i]}\right)\Gamma_{CG}(s+1).\\
&\hspace{2cm} \text{(translation formula)}
\end{align}
For all $s\in\mathbb Z_p$ and $n\ge1$ with $(n,q)=1$, we have
\begin{align}
 \Gamma_{CG}(s)\Gamma_{CG}(1-s)&=\Gamma_{CG}(0),\label{eq:reflection}\\
 &\hspace{2cm} \text{(reflection formula)}\\
 \frac{\prod_{a=0}^{n-1}\Gamma_{CG}(s+a/n)}{\Gamma_{CG}(ns)}
   &=\Gamma_{CG}(0)^{(n-1)/2}.\label{eq:multiplication}\\
   &\hspace{2cm} \text{(multiplication formula)}
\end{align}
If $n$ is even, then $q$ is odd: the square root on the right is defined by
$\Gamma_{CG}(0)^{1/2}=\prod_{i\ge0}F_i(\theta)^{(q-1)/2}$,
where $F_i$ is as in the preceding proof.
\end{thm}

We can lift these functional equations to the deformation series $\mathcal{G}(s, t)$. {The following can be shown in the same way as in the proof of} Theorem \ref{thm:arith gamma fcn equations}:
\begin{thm}
With the same conventions, the deformation series satisfy
\begin{align}
 \mathcal G(s,t)&=\left(\prod_{i=1}^{r}\left(1-\frac{t}{\theta^{q^i}}\right)^{-1}\right)
                       \mathcal G(s+1,t)\quad(s\ne0),\label{eq:deform translation}\\
&\hspace{2cm} \text{(translation formula)}\\
 \mathcal G(s,t)\mathcal G(1-s,t)&=\mathcal G(0,t),\label{eq:deform reflection}\\
 &\hspace{2cm} \text{(reflection formula)}\\
 \frac{\prod_{a=0}^{n-1}\mathcal G(s+a/n,t)}{\mathcal G(ns,t)}
   &=\mathcal G(0,t)^{(n-1)/2}.\label{eq:deform multiplication}\\
   &\hspace{2cm} \text{(multiplication formula)}
\end{align}
For even $n$, use $\mathcal G(0,t)^{1/2}=\prod_{i\ge0}F_i(t)^{(q-1)/2}$.
\end{thm}

Now we can show the functional equations for Carlitz-Goss type polygamma {functions}:
\begin{thm}\label{eq:fcn eqn CG gamma}
For $m\ge0$, $s\in\mathbb{Z}_p\backslash \{0\}$ and $r=\ord_q(s)$, we have
\begin{align}\label{eq:translation CG poly}
 &\psi_{CG}^m(s,t)=\psi_{CG}^m(s+1,t)
                   +\sum_{i=1}^{r}\frac1{(\theta^{q^i}-t)^{m+1}}.\\
 &\hspace{0cm}\text{(Carlitz-Goss type polygamma translation formula)}
\end{align}
For $s\in\mathbb Z_p$ and $(n,q)=1$, we have
\begin{align}
 &\psi_{CG}^m(s,t)+\psi_{CG}^m(1-s,t)=\psi_{CG}^m(0,t),
       \label{eq:reflection CG poly}\\
       &\hspace{0cm}\text{(Carlitz-Goss type polygamma reflection formula)}\\
 &\sum_{a=0}^{n-1}\psi_{CG}^m(s+a/n,t)-\psi_{CG}^m(ns,t)=\frac{n-1}{2}\psi_{CG}^m(0,t).
       \label{eq:multiplication CG poly}\\
       &\hspace{0cm}\text{(Carlitz-Goss type polygamma multiplication formula)}
\end{align}
\end{thm}
\begin{proof}
For the translation formula \eqref{eq:translation CG poly},
the finite product factor in \eqref{eq:deform translation} has logarithmic derivative
\[
 \frac{\partial_t\prod_{i=1}^{r}(1-t/\theta^{q^i})^{-1}}
      {\prod_{i=1}^{r}(1-t/\theta^{q^i})^{-1}}
       =\sum_{i=1}^{r}\frac1{\theta^{q^i}-t}.
\]
Thus {taking the logarithmic derivative using} $\D_t$ of \eqref{eq:deform translation} gives
\[
 \psi_{CG}(s,t)=\psi_{CG}(s+1,t)
                         +\sum_{i=1}^{r}\frac1{\theta^{q^i}-t}.
\]
Apply $\partial_t^{(m)}$ and use \eqref{equation:hyperderivative kochubei term} with $d=1$ to obtain
\[
 \psi_{CG}^m(s,t)=\psi_{CG}^m(s+1,t)
                         +\sum_{i=1}^{r}\frac1{(\theta^{q^i}-t)^{m+1}},
\]
which is \eqref{eq:translation CG poly}.

For the reflection formula \eqref{eq:reflection CG poly}, the generalized Leibniz rule applied to \eqref{eq:deform reflection} yields
\[
 \frac{\partial_t\mathcal G(s,t)}{\mathcal G(s,t)}
 +\frac{\partial_t\mathcal G(1-s,t)}{\mathcal G(1-s,t)}
 =\frac{\partial_t\mathcal G(0,t)}{\mathcal G(0,t)}.
\]
Thus $\psi_{CG}(s,t)+\psi_{CG}(1-s,t)=\psi_{CG}(0,t)$.
Applying $\partial_t^{(m)}$ proves \eqref{eq:reflection CG poly}.

For the multiplication formula \eqref{eq:multiplication CG poly}, first we put
$U(t)=\prod_{a=0}^{n-1}\mathcal G(s+a/n,t)$ and
$V(t)=\mathcal G(ns,t)$.  
Then we have
\begin{align*}
 \frac{\partial_t(U(t)/V(t))}{U(t)/V(t)}
 &=\frac{\partial_tU(t)}{U(t)}-\frac{\partial_tV(t)}{V(t)}=\sum_{a=0}^{n-1}\psi_{CG}(s+a/n,t)-\psi_{CG}(ns,t).
\end{align*}
If $n$ is odd, set $h=(n-1)/2\in\mathbb Z$; then
\[
 \frac{\partial_t(\mathcal G(0,t)^h)}{\mathcal G(0,t)^h}
       =h\psi_{CG}(0,t).
\]
If $n$ is even, write the right-hand side of
\eqref{eq:deform multiplication} as
$\mathcal G(0,t)^{(n-2)/2}S(t)$ with
$S(t)^2=\mathcal G(0,t)$ and the specified choice of $S(t)$.
Here $p\ne2$, so
\[
 2\frac{\partial_tS(t)}{S(t)}=\psi_{CG}(0,t),
 \qquad
 \frac{n-2}{2}\psi_{CG}(0,t)+\frac{\partial_tS(t)}{S(t)}
       =\frac{n-1}{2}\psi_{CG}(0,t).
\]
Hence in both cases {taking the logarithmic derivative using} $\D_t$ gives the desired multiplication formula for $m=0$.  Applying $\partial_t^{(m)}$
gives \eqref{eq:multiplication CG poly}. 
\end{proof}

\subsection{Explicit formula and functional equations {for} arithmetic polygamma {functions}}

We now derive explicit formulae and functional equations
for the arithmetic polygamma functions introduced in
Definition~\ref{def:arithmetic polygamma}.

The arithmetic polygamma functions differ from the corresponding
Carlitz--Goss type values by an explicit finite rational correction.
\begin{prop}\label{prop:arithmetic explicit}
Let $s=\sum_{i\ge0}s_iq^i\in\mathbb Z_p$, with $0\le s_i\le q-1$.
For $m\ge0$,
\begin{align}\label{prop:explicit formula arith polygamma}
 \psi_a^m(s+1)
 &=-\sum_{i\ge1}\frac{s_i}{[i]^{m+1}}\\
 &\quad+\sum_{\substack{i\ge1\\q^i\le m}}s_i
    \sum_{b=1}^{\lfloor m/q^i\rfloor}
    (-1)^{b+1}\binom{m-(q^i-1)b}{b}
       \frac1{[i]^{m+1-(q^i-1)b}}.\notag
\end{align}
\end{prop}
\begin{proof}
We first compute the logarithmic derivative {using} $\D_{\theta}$.  For $i\ge1$, put
\[
 H_i(\theta)=\prod_{j=0}^{i-1}
       (1-\theta^{q^j}/\theta^{q^i})^{s_i}
 =\theta^{-i s_iq^i}
       \prod_{j=0}^{i-1}(\theta^{q^i}-\theta^{q^j})^{s_i}.
\]
The hyperderivative of $\theta^{-i s_iq^i}$ is zero,
since its exponent is divisible by $p$. Also
$\partial_\theta(\theta^{q^i})=0$ for $i\ge1$, and
$\partial_\theta(\theta^{q^j})=0$ for $j\ge1$.
Thus only the factor with $j=0$ contributes, and it contributes
\begin{align}\label{eqn:series exp of arith digamma}
 \frac{\partial_\theta H_i}{H_i}
 =s_i\frac{\partial_\theta(\theta^{q^i}-\theta)}{\theta^{q^i}-\theta}
 =-\frac{s_i}{[i]}.
\end{align}
Therefore we obtain
\begin{align}\label{equation:log hyp deriv of basic poly}
 \psi_a(s+1)=\frac{\partial_\theta\Gamma_{CG}(s+1)}{\Gamma_{CG}(s+1)}
       =-\sum_{i\ge1}\frac{s_i}{[i]}.
\end{align}


The following formula {was} obtained by Komatsu in \cite[Lemma 2]{Ko18}.

\begin{equation}\label{equation:higher hyp deriv of basic poly}
 \partial_\theta^{(m)}\frac1{[i]}
 =\sum_{b=0}^{\lfloor m/q^i\rfloor}
      (-1)^b\binom{m-(q^i-1)b}{b}
           \frac1{[i]^{m+1-(q^i-1)b}}.
\end{equation}

Then, by using \eqref{equation:higher hyp deriv of basic poly}, {termwise hyperderivative} of the series expression \eqref{equation:log hyp deriv of basic poly} gives
\begin{align}
 \psi_a^m(s+1)
 &=-\sum_{i\ge1}s_i
    \sum_{b=0}^{\lfloor m/q^i\rfloor}
      (-1)^b\binom{m-(q^i-1)b}{b}
                  \frac{1}{[i]^{m+1-(q^i-1)b}}\\
&=-\sum_{i\ge1}s_i[i]^{-m-1}+\sum_{\substack{i\ge1\\q^i\le m}}s_i
    \sum_{b=1}^{\lfloor m/q^i\rfloor}
       (-1)^{b+1}\binom{m-(q^i-1)b}{b}
                     \frac{1}{[i]^{m+1-(q^i-1)b}}.
\end{align}
Therefore we obtain \eqref{prop:explicit formula arith polygamma}.
\end{proof}
In particular, for $s=1/(1-q)$,
\[
 \psi_a^m\left(1+\frac1{1-q}\right)
 =-\zeta_K(m+1)+R_m,
\]
where
\[
 R_m=\sum_{\substack{i\ge1\\q^i\le m}}
     \sum_{b=1}^{\lfloor m/q^i\rfloor}
       (-1)^{b+1}\binom{m-(q^i-1)b}{b}
       [i]^{-m-1+(q^i-1)b}\in k.
\]
More generally,
\begin{equation}\label{eq:arithmetic CG finite correction}
 \psi_a^m(s+1)-\psi_{CG}^m(s+1,\theta)\in k
 \qquad(s\in\mathbb Z_p,\ m\ge0).
\end{equation}
\begin{thm}\label{eq:fcn eqn arith gamma}
For $s\ne0$, set $r=\operatorname{ord}_q(s)$ as above.  Then
\begin{align}\label{eq:translation arith poly}
 &\psi_a^m(s)=\psi_a^m(s+1)
            +\sum_{i=1}^{r}\partial_\theta^{(m)}\frac1{[i]}.\\
&\hspace{0cm}\text{(arithmetic polygamma translation formula)}
\end{align}
For all $s\in\mathbb Z_p$, $m\ge0$, and $n\ge1$ with $(n,q)=1$, we have
\begin{align}
 &\psi_a^m(s)+\psi_a^m(1-s)=\psi_a^m(0),\label{eq:reflection arith poly}\\
&\hspace{0cm}\text{(arithmetic polygamma reflection formula)}\\
 &\sum_{a=0}^{n-1}\psi_a^m(s+a/n)-\psi_a^m(ns)=\frac{n-1}{2}\psi_a^m(0).\label{eq:multiplication arith poly}\\
   &\hspace{0cm}\text{(arithmetic polygamma multiplication formula)}
\end{align}
The coefficient $(n-1)/2$ {is interpreted according to} the same convention as in
Theorem~\ref{eq:fcn eqn CG gamma}.
\end{thm}
\begin{proof}
In these calculations the index $s$ and the integer $n$ are fixed;
the differentiation variable is $\theta$.
For $i\ge1$, we have
\[
 \partial_\theta(\theta^{q^i})=0,
 \qquad \partial_\theta[i]=-1,
\]
and therefore
\[
 \frac{\partial_\theta(\theta^{q^i}/[i])}{\theta^{q^i}/[i]}
 =\frac{\partial_\theta(\theta^{q^i})}{\theta^{q^i}}
       -\frac{\partial_\theta[i]}{[i]}
 =\frac1{[i]}.
\]
Taking the logarithmic derivative of \eqref{eq:translation} gives
\[
 \psi_a(s)=\psi_a(s+1)+\sum_{i=1}^{r}\frac1{[i]}.
\]
Applying $\partial_\theta^{(m)}$ to both sides 
immediately yields \eqref{eq:translation arith poly},
and each summand is explicitly given by
\eqref{equation:higher hyp deriv of basic poly}.

The logarithmic derivative of the reflection formula \eqref{eq:reflection} is
\begin{align*}
 \frac{\partial_\theta\Gamma_{CG}(s)}{\Gamma_{CG}(s)}
 +\frac{\partial_\theta\Gamma_{CG}(1-s)}{\Gamma_{CG}(1-s)}
 &=\frac{\partial_\theta\Gamma_{CG}(0)}{\Gamma_{CG}(0)},
\end{align*}
or $\psi_a(s)+\psi_a(1-s)=\psi_a(0)$.
Applying $\partial_\theta^{(m)}$ proves \eqref{eq:reflection arith poly}.

Finally, the logarithmic derivative of the left-hand side of
\eqref{eq:multiplication} is
\[
 \sum_{a=0}^{n-1}
    \frac{\partial_\theta\Gamma_{CG}(s+a/n)}{\Gamma_{CG}(s+a/n)}
 -\frac{\partial_\theta\Gamma_{CG}(ns)}{\Gamma_{CG}(ns)}
 =\sum_{a=0}^{n-1}\psi_a(s+a/n)-\psi_a(ns).
\]
For odd $n$, {the} logarithmic derivative of
$\Gamma_{CG}(0)^{(n-1)/2}$ gives
$((n-1)/2)\psi_a(0)$ with the integer exponent reduced in $\mathbb{F}_q$.  For even $n$, $p\ne2$; {taking the hyperderivative using} $\D_{\theta}$ of the identity $S^2=\Gamma_{CG}(0)$ for the chosen square root yields
$\partial_\theta S/S=\psi_a(0)/2${, giving} the same coefficient.
Thus
\[
 \sum_{a=0}^{n-1}\psi_a(s+a/n)-\psi_a(ns)
       =\frac{n-1}{2}\psi_a(0).
\]
Therefore, by applying $\partial_\theta^{(m)}$ we obtain \eqref{eq:multiplication arith poly}.
\end{proof}






\section{$t$-motivic interpretation of polygamma values}\label{section:t-motivic int}
The definition of {an} Anderson $t$-motive (also known as {a} dual $t$-motive or {a} $t$-comotive) is {given} in \cite{ABP04} {in} the following form:

\begin{defn}[\cite{ABP04}]\label{defn:higher level pre-t-motive}
For $r\in\mathbb{N}$, let $\overline{k}[t, \sigma]$ be the noncommutative polynomial ring subject to the relation
\[
	\sigma f:=f^{(-1)}\sigma\ \text{for all $f\in\overline{k}[t]$}.
\]
{
Here $f^{(-1)}$ is the $(-1)$-th Frobenius twisting of $f$ (see \eqref{Frobenius twisting}).
}
An {\it Anderson $t$-motive} is a left $\overline{k}[t, \sigma]$-module $M$ satisfying the following three conditions: 
\begin{enumerate}
    \item $M$ is free and finitely generated over $\overline{k}[t]$,
    \item $M$ is free and finitely generated over $\overline{k}[\sigma]$,
    \item for sufficiently large $N>0$, we have $(t-\theta)^N M \subseteq \sigma M$.
\end{enumerate}
 \end{defn}

A left $\overline{k}[t,\sigma]$-module $M$ is called a
\emph{Frobenius module} if its underlying $\overline{k}[t]$-module
is free and finitely generated.
We define the rank of $M$ to be its rank as an $\overline{k}[t]$-module.
A morphism of Frobenius modules is an $\overline{k}[t]$-linear
map commuting with the action of $\sigma$.
In particular, every Anderson $t$-motive is a Frobenius module. Thus we define the rank of an Anderson $t$-motive {to be its rank} as a Frobenius module.

 Once we fix a free $\overline{k}[t]$-module $M$ of rank $d$ with a fixed $\overline{k}[t]$-basis ${\bf m}=(m_1, \ldots, m_d)^{tr}$ and $\Phi\in \Mat_{d}(\overline{k}[t])$, we can uniquely determine the structure of {a} Frobenius module on $M$ by setting $\sigma {\bf m} = \Phi {\bf m}$ (cf. \cite[\S 3.2.3]{P08}).
 In this case, we call $M$ the Frobenius module defined by $\Phi$. 

\begin{eg}
\label{example:Carlitz-tensor-powers}
The Carlitz dual $t$-motive $M_C$ is the free
$\overline{k}[t]$-module
\[
M_C:=\overline{k}[t]e
\]
equipped with the $\sigma$-action
\[
\sigma(fe):=f^{(-1)}(t-\theta)e
\qquad (f\in\overline{k}[t]).
\]

For each integer $n\geq 1$, consider the tensor power
\[
M_{C^{\otimes n}}
:=
\underbrace{
M_C\otimes_{\overline{k}[t]}\cdots
\otimes_{\overline{k}[t]}M_C
}_{n\text{ factors}},
\]
equipped with the diagonal $\sigma$-action.
Writing $e_n:=e\otimes\cdots\otimes e$, we have
\[
M_{C^{\otimes n}}=\overline{k}[t]e_n,
\qquad
\sigma(fe_n)=f^{(-1)}(t-\theta)^n e_n
\qquad (f\in\overline{k}[t]).
\]
Thus, the matrix representing the $\sigma$-action
with respect to the basis $e_n$ is
$\bigl((t-\theta)^n\bigr)$.

As a left $\overline{k}[\sigma]$-module,
$M_{C^{\otimes n}}$ is free with basis
\[
e_n,\;te_n,\;\ldots,\;t^{n-1}e_n.
\]
Moreover,
\[
(t-\theta)^nM_{C^{\otimes n}}=\sigma{M_{C^{\otimes n}}}.
\]
Hence $M_{C^{\otimes n}}$ is a dual $t$-motive of rank $1$
over $\overline{k}[t]$ and rank $n$ over
$\overline{k}[\sigma]$
(cf.~\cite[\S 3.4.3]{P08}).
\end{eg}

\begin{prop}[{\cite[Proposition 3.4.7(a)]{P08}}]
\label{proposition;rat of pre-t-motive}
Let $M$ be an Anderson $t$-motive of rank $d$ over
$\overline{k}[t]$.
Choose an $\overline{k}[t]$-basis
$\mathbf m=(m_1,\ldots,m_d)^{\mathsf T}$ of $M$, and let
$\Phi\in\operatorname{Mat}_d(\overline{k}[t])$ be determined by
\[
  \sigma\mathbf m=\Phi\mathbf m.
\]
Then $M$ is rigid analytically trivial if and only if there exists
a matrix $\Psi\in\operatorname{GL}_d(\mathbb T)$ satisfying
\[
  \Psi^{(-1)}=\Phi\Psi.
\]
\end{prop}
Such a matrix $\Psi$ is called a
\emph{rigid analytic trivialization} of $\Phi$.

Let us write $\Psi^{-1}=\Theta=(\Theta_{ij})$. When an entry $\Theta_{ij}$ converges at $t=\theta$, the value $\Theta_{ij}|_{t=\theta}$ is called a \textit{period} of $M$ (cf.~\cite{P08}). The following proposition proves that the entries of the matrices $\Psi$ we consider {below} are entire.

\begin{prop}[{\cite[Proposition 3.1.3]{ABP04}}] \label{ABP04-3.1.3}
 For a given matrix
        $ \Phi \in \operatorname{Mat}_{d \times d}(\overline{k}[t]),$
    suppose that there exists  
    $\psi \in \operatorname{Mat}_{d\times 1}(\mathbb{T})$
    such that $ \psi^{(-1)}=\Phi \psi$.
    If $\det \Phi|_{t=0} \neq 0$, then all the entries of $\psi$ are entire.
\end{prop}

\subsection{Pellarin type polygamma case}\label{t-motivic int pellarin gamma}
We first recall the definition of the functions $\Omega_l$
from \cite[Section 3.2]{CPTY10}.
For each integer $l\geq 1$, we fix a $(q^l-1)$th root
$(-\theta)^{1/(q^l-1)}$ of $-\theta$ and define
\begin{equation}\label{definition:Omega_l}
\Omega_l(t)
:=
(-\theta)^{-\frac{q^l}{q^l-1}}
\prod_{i=1}^{\infty}
\left(1-\frac{t}{\theta^{q^{il}}}\right)
\in\mathbb{E}.
\end{equation}

When $l=1$, we write $\Omega:=\Omega_1$. Carlitz period is defined by
\[
\tilde{\pi}:=(\Omega^{-1})|_{t=\theta}.
\]
We can interpret polygamma values using {an} Anderson $t$-motive. First we {consider} the Frobenius module $M_m$ of rank $2$ over $\ol{k}[t]$ defined by the matrix
$$
    \Phi_m=
    \begin{pmatrix}
    (t-\theta)^{m+1} & 0 \\
    (-1)^{m+1} & (t-\theta)^{m+1}
       \end{pmatrix}.
$$
Then, $\Phi_m$ satisfies the relation $\Psi_m^{(-1)}=\Phi_m\Psi_m$, where
$
    \Psi_m:=
    \begin{pmatrix}
    \Omega^{m+1} & 0 \\
   \Omega^{m+1}\psi_{P}^{m}(t) & \Omega^{m+1}
    \end{pmatrix}.
$
Then, the Frobenius module $M_m$ fits into a short exact sequence
\[
0\longrightarrow M_{C^{\otimes(m+1)}}
\longrightarrow M_m
\longrightarrow M_{C^{\otimes(m+1)}}
\longrightarrow0.
\]
Since Anderson $t$-motives are closed under extensions in the category of Frobenius modules, $M_m$ is an Anderson $t$-motive. One can check this in the same manner {as in} the proof {of} \cite[Lemma 7.1]{PR03}.
Therefore $\Psi_m$ is a rigid analytic trivialization of $M_{m}$. 
{We can} obtain the period matrix of $M_{m}$ as $\Psi_m^{-1}|_{t=\theta}${, given by}
\[
\Psi_m^{-1}|_{t=\theta}= 
	\begin{pmatrix}
    \tilde{\pi}^{m+1} & 0 \\
    -\tilde{\pi}^{m+1}\psi_{P}^{m}(\theta) & \tilde{\pi}^{m+1}  
    \end{pmatrix}.
\]

Thus $-\widetilde\pi^{m+1}\psi_P^m(\theta)$ is a period of the Anderson $t$-motive $M_m$.  

\subsection{Carlitz-Goss type polygamma case}

Fix $l\ge1$ and $m\ge0$.
Choose $\xi_l\in\mathbb F_{q^l}$ such that
$1,\xi_l,\ldots,\xi_l^{l-1}$ is an $\mathbb F_q$-basis.
Define $A\in\Mat_l(\overline k[t])$ by
\[
 A_{a,a+1}=1\ (1\le a<l),\qquad A_{l,1}=(t-\theta)^{m+1},
\]
with all other entries zero.  For $l=1$, this means $A=((t-\theta)^{m+1})$.
Let $B$ have {a single nonzero entry,} $B_{l,1}=(-1)^m$, and set
\[
 \Phi_{m,l}=\begin{pmatrix}A&0\\B&A\end{pmatrix}.
\]

That is, $\Phi_{m,l}$ is expressed as the following matrix:
\begin{align}
\Phi_{m,l} &=
\begin{pmatrix}
0 &1 &0 &\cdots &0
  &\multicolumn{4}{c}{}\\
0 &0 &1 &\cdots &0
  &\multicolumn{4}{c}{}\\
\vdots &\vdots &\ddots &\ddots &\vdots
  &\multicolumn{4}{c}{\mbox{\Large $0$}}\\
0 &0 &\cdots &0 &1
  &\multicolumn{4}{c}{}\\
(t-\theta)^{m+1} &0 &\cdots &\cdots &0
  &\multicolumn{4}{c}{}\\
0      &0      &\cdots &\cdots &0      &0      &1        & 0      & \cdots & 0\\
\vdots &\vdots &\cdots &\cdots &\vdots      &0      &0        & 1      & \cdots & 0\\
\vdots      &\vdots &\cdots &\cdots &\vdots &\vdots &\vdots   & \ddots & \ddots    &\vdots\\
0      &\vdots &\cdots &\cdots &\vdots &0 &0   &\cdots  & 0   &1\\
(-1)^{m}     &0      &\cdots &\cdots &0      &(t-\theta)^{m+1} &0      &\cdots &\cdots & 0
\end{pmatrix}.
\end{align}

We note that the Frobenius module $N$ defined by $A$ is an Anderson $t$-motive associated to $m+1$th tensor power of {a} rank $l$ Drinfeld module $C_l$ (cf. \cite{CPTY10}).

{Let} $M_{m,l}$ {be} the Frobenius module defined by the matrix $\Phi_{m,l}$. 
Then, there is an exact sequence
\[
 0\longrightarrow N\longrightarrow M_{m,l}
       \longrightarrow N\longrightarrow0.
\]
{Thus, as in} the case of $M_m$ discussed in Section \ref{t-motivic int pellarin gamma}, $M_{m,l}$ is also an Anderson $t$-motive.

For $0\le j<l$, put
\[
 \psi_{CG,l}^m(j):=\psi_{CG}^m\left(1+\frac{q^j}{1-q^l},t\right)
 =-\sum_{\substack{i\ge1\\i\equiv j\ ({\rm mod}\ l)}}
       \frac{1}{(\theta^{q^i}-t)^{m+1}}.
\]
For $l\ge2$ these functions satisfy
\begin{align}
 (\psi_{CG,l}^m(1))^{(-1)}
   &=\psi_{CG,l}^m(0)-(\theta-t)^{-(m+1)},\label{eq:cg polygamma frob diff1}\\
 (\psi_{CG,l}^m(0))^{(-1)}
   &=\psi_{CG,l}^m(l-1),\label{eq:cg polygamma frob diff2}\\
 (\psi_{CG,l}^m(j))^{(-1)}
   &=\psi_{CG,l}^m(j-1)\quad(2\le j<l).\label{eq:cg polygamma frob diff3}
\end{align}
For each $l\ge1$, we have
\[
 (\psi_{CG,l}^m(0))^{(-l)}=\psi_{CG,l}^m(0)-(\theta-t)^{-(m+1)}.
\]
We define the
following matrix: 
\[
\Psi_{m,l}=
\begin{pmatrix}
C & 0_{l\times l}\\
D & C
\end{pmatrix}\in\Mat_{2l}(\mathbb{T})
\]
where 
\begin{align*}
 &C=\begin{pmatrix}
 \Omega_l^{m+1}&\xi_l\Omega_l^{m+1}&\cdots&\xi_l^{l-1}\Omega_l^{m+1}\\
 (\Omega_l^{m+1})^{(-1)}&(\xi_l\Omega_l^{m+1})^{(-1)}&\cdots&
       (\xi_l^{l-1}\Omega_l^{m+1})^{(-1)}\\
 \vdots&\vdots&&\vdots\\
 (\Omega_l^{m+1})^{(-l+1)}&(\xi_l\Omega_l^{m+1})^{(-l+1)}&\cdots&
       (\xi_l^{l-1}\Omega_l^{m+1})^{(-l+1)}
 \end{pmatrix}\\
&D=\begin{pmatrix}
        \Omega_l^{m+1}\psi^m_{CG,l}(0) &\xi_l\Omega_l^{m+1}\psi^m_{CG,l}(0) &\cdots &\xi_l^{l-1}\Omega_l^{m+1}\psi^m_{CG,l}(0)\\
        (\Omega_l^{m+1})^{(-1)}\psi^m_{CG,l}(l-1) &(\xi_l\Omega_l^{m+1})^{(-1)}\psi^m_{CG,l}(l-1) &\cdots &(\xi_l^{l-1}\Omega_l^{m+1})^{(-1)}\psi^m_{CG,l}(l-1)\\
        \vdots &\vdots &\cdots &\vdots\\
        (\Omega_l^{m+1})^{(-l+1)}\psi^m_{CG,l}(1) &(\xi_l\Omega_l^{m+1})^{(-l+1)}\psi^m_{CG,l}(1) &\cdots &(\xi_l^{l-1}\Omega_l^{m+1})^{(-l+1)}\psi^m_{CG,l}(1)
        \end{pmatrix}.        
\end{align*}


We check the equation $\Psi_{m,l}^{(-1)}=\Psi_{m,l}\Psi_{m,l}$ row by row.  
Let $C_a$ denote row $a+1$ of $C$
for $0\le a<l$.  From the definition of $C$,
\[
 C_a^{(-1)}=C_{a+1}\quad(0\le a<l-1).
\]
Also $\xi_l^{(-l)}=\xi_l$ and
$\Omega_l^{(-l)}=(t-\theta)\Omega_l$, so
\[
 C_{l-1}^{(-1)}=(t-\theta)^{m+1}C_0.
\]
These are precisely the row equations $C^{(-1)}=AC$.

{Row} $a+1$ of $D$ is $D_a=C_a \psi_{CG,l}^m(j_a)$ where $j_a$ is the unique integer in $\{0,\ldots,l-1\}$ congruent to $-a$ modulo $l$.
If $a<l-1$, then $j_a=0$ for $a=0$, or $j_a\ge2$ for $a>0$.
The Frobenius difference equations \eqref{eq:cg polygamma frob diff2}, \eqref{eq:cg polygamma frob diff3} {gives} $ \psi_{CG,l}^m(j_a)^{(-1)}= \psi_{CG,l}^m(j_{a+1})$.
Then it follows that
\[
 D_a^{(-1)}=C_{a+1}\psi_{CG,l}^m(j_{a+1})=D_{a+1}
       \quad(0\le a<l-1).
\]
For $l\ge2$, the final row has $j_{l-1}=1$, whence
\begin{align*}
 D_{l-1}^{(-1)}
 &=(t-\theta)^{m+1} C_0\bigl(\psi_{CG,l}^m(0) -(\theta-t)^{-(m+1)}\bigr)=(t-\theta)^{m+1}D_0
       -\frac{(t-\theta)^{m+1}}{(\theta-t)^{m+1}}C_0\\
 &=(t-\theta)^{m+1}D_0+(-1)^mC_0.
\end{align*}
When $l=1$, the identity $\psi_{CG,l}^m(0)^{(-1)}=\psi_{CG,l}^m(0)-(\theta-t)^{-(m+1)}$
gives exactly the same last-row calculation.
Thus $D^{(-1)}=BC+AD$ for every $l\ge1$, and block multiplication gives
\[
 \Psi_{m,l}^{(-1)}=
 \begin{pmatrix}AC&0\\BC+AD&AC\end{pmatrix}
 =\begin{pmatrix}A&0\\B&A\end{pmatrix}
  \begin{pmatrix}C&0\\D&C\end{pmatrix}
 =\Phi_{m,l}\Psi_{m,l}.
\]

Next we check {that the matrix belongs to} $\GL_{2l}(\mathbb{T})$.
The matrix $C$ is nothing but the rigid analytic trivialization of the Anderson $t$-motive introduced in \cite[Section 3.2]{CPTY10}.   
Thus $C\in\GL_l(\mathbb T)$.
The functions $\psi_{CG,l}^m(j)$ belong to $\mathbb T$ by their series {expressions}, so $D\in\Mat_l(\mathbb T)$ as well.  The explicit block
inverse is
\[
 \begin{pmatrix}C&0\\D&C\end{pmatrix}^{-1}
 =\begin{pmatrix}C^{-1}&0\\-C^{-1}DC^{-1}&C^{-1}\end{pmatrix},
\]
as is verified by multiplying in either order.
This proves $\Psi_{m,l}\in\GL_{2l}(\mathbb T)$.
Finally, $\det A=(-1)^{l-1}(t-\theta)^{m+1}$ and
$\det\Phi_{m,l}=(\det A)^2=(t-\theta)^{2(m+1)}$.
In particular $\det\Phi_{m,l}(0)\ne0$, and
Proposition~\ref{ABP04-3.1.3} applied to the columns of $\Psi_{m,l}$
shows that every entry belongs to $\mathbb E$.
We have 
\[
\Psi_{m,l}^{-1}|_{t=\theta}=
\begin{pmatrix}
C^{-1} & 0_{l\times l}\\
-C^{-1}DC^{-1} & C^{-1}
\end{pmatrix}|_{t=\theta}.
\]

We can describe $C^{-1}$ {as follows}. 
Let $\eta_0, \ldots, \eta_{l-1}$ be the trace-dual basis of
$1, \xi_l, \ldots, \xi_l^{l-1}$; that is,
\[
\operatorname{Tr}_{\mathbb{F}_{q^l}/\mathbb{F}_q}
\bigl(\eta_i\xi_l^j\bigr)
=\delta_{ij}
\qquad (0\leq i,j\leq l-1).
\]
Then the inverse matrix of $C$ is given by
\[
C^{-1}=
\begin{pmatrix}
\dfrac{\eta_0}{\Omega_l^{m+1}}
&
\left(\dfrac{\eta_0}{\Omega_l^{m+1}}\right)^{(-1)}
&
\cdots
&
\left(\dfrac{\eta_0}{\Omega_l^{m+1}}\right)^{(-l+1)}
\\
\dfrac{\eta_1}{\Omega_l^{m+1}}
&\left(\dfrac{\eta_1}{\Omega_l^{m+1}}\right)^{(-1)}
&\cdots
&\left(\dfrac{\eta_1}{\Omega_l^{m+1}}\right)^{(-l+1)}
\\
\vdots
&\vdots 
&\cdots 
&\vdots
\\
\dfrac{\eta_{l-1}}{\Omega_l^{m+1}}
&\left(\dfrac{\eta_{l-1}}{\Omega_l^{m+1}}\right)^{(-1)}
&\cdots
&\left(\dfrac{\eta_{l-1}}{\Omega_l^{m+1}}\right)^{(-l+1)}
\end{pmatrix}.
\]

Indeed, denoting the matrix on the right-hand side by $N$,
we obtain
\begin{align*}
(NC)_{i+1,j+1}
&=
\sum_{r=0}^{l-1}
\left(\frac{\eta_i}{\Omega_l^{m+1}}\right)^{(-r)}
\left(\xi_l^j\Omega_l^{m+1}\right)^{(-r)}
=
\sum_{r=0}^{l-1}
\bigl(\eta_i\xi_l^j\bigr)^{(-r)}
=
\operatorname{Tr}_{\mathbb{F}_{q^l}/\mathbb{F}_q}
\bigl(\eta_i\xi_l^j\bigr)
\\
&=\delta_{ij}
\qquad (0\leq i,j\leq l-1).
\end{align*}

Here the maps $x\mapsto x^{(-r)}$, for $0\le r<l$, run through
$\Gal(\mathbb F_{q^l}/\mathbb F_q)$, so $NC=I_l$ and $N=C^{-1}$.
The entries of $C^{-1}(\theta)$ are algebraic multiples of the
$(m+1)$-st powers of entries of the period matrix associated with $C_l$
(cf.\ \cite[Section 3.2]{CPTY10}).
Writing $D=(\operatorname{diag}(\psi_{CG,l}^m(j_a))_{0\le a<l})C$
shows that each column of
the off-diagonal block $-C^{-1}DC^{-1}$ is the corresponding column of
$C^{-1}$ multiplied by the negative of one of these polygamma functions.
Consequently the values
\[
 \psi_{CG}^m\left(1+\frac{q^j}{1-q^l},\theta\right)\quad(0\le j<l)
\]
appear in the entries of the period matrix $\Psi_{m,l}^{-1}(\theta)$.

\section{Algebraic independence of polygamma values}

\subsection{Key Lemmas}
We first record the elementary algebra needed to pass from hyperderivatives
to logarithmic hyperderivatives.  
Retaining the positive orders divisible by $p$ as auxiliary variables is essential in this argument.

\begin{lem}\label{lem:hyp der of inv Pellarin gamma}
\label{lem:hyp der of inv gamma:key formula}
Let $K$ be a field of characteristic $p$, and let $L$ be
a field extension of $K$.
Let $t$ be an indeterminate over $L$, and let
$f\in L((t))$ be nonzero.

For $r\ge1$,
\begin{equation}\label{proof:lem:hyp der of inv gamma:key formula}
 \partial_t^{(r)}(f^{-1})
 =-f^{-1}\sum_{a=1}^{r}\partial_t^{(a)}f\,
                              \partial_t^{(r-a)}(f^{-1}).
\end{equation}
In particular,
\[
 \partial_t^{(r)}(f^{-1})
 \in K(f,\partial_t^{(1)}f,\ldots,\partial_t^{(r)}f).
\]
Moreover, for every $r\ge0$,
\[
 K\bigl(\partial_t^{(i)}f \mid 0\le i\le r\bigr)
 =
 K\bigl(\partial_t^{(i)}(f^{-1}) \mid 0\le i\le r\bigr).
\]
\end{lem}
\begin{proof}
Since $f$ is a nonzero element of $L((t))$, its inverse
$f^{-1}$ also belongs to $L((t))$.
For each $r\ge1$, the generalized Leibniz rule applied to
$ff^{-1}=1$ gives
\[
 0=\partial_t^{(r)}(1)
  =\partial_t^{(r)}(ff^{-1})
  =\sum_{a=0}^{r}
     \partial_t^{(a)}f\,
     \partial_t^{(r-a)}(f^{-1}).
\]
Since $\partial_t^{(0)}f=f$, the term with $a=0$ is
$f\,\partial_t^{(r)}(f^{-1})$.
Isolating this term and dividing by $f$, we obtain
\[
 \partial_t^{(r)}(f^{-1})
 =-f^{-1}\sum_{a=1}^{r}
      \partial_t^{(a)}f\,
      \partial_t^{(r-a)}(f^{-1}),
\]
which is
\eqref{proof:lem:hyp der of inv gamma:key formula}.
For example, taking $r=1$ gives
\[
 \partial_t^{(1)}(f^{-1})
 =-\frac{\partial_t^{(1)}f}{f^2}.
\]
Taking $r=2$ and substituting this expression into the
recurrence gives
\begin{align*}
 \partial_t^{(2)}(f^{-1})
 &=-f^{-1}\left(
      \partial_t^{(1)}f\,
      \partial_t^{(1)}(f^{-1})
      +\partial_t^{(2)}f\,f^{-1}
    \right)\\
 &=\frac{(\partial_t^{(1)}f)^2}{f^3}
   -\frac{\partial_t^{(2)}f}{f^2}.
\end{align*}

For each $r\ge0$, define the subfield
\[
 K_r
 :=K\bigl(\partial_t^{(i)}f \mid 0\le i\le r\bigr)
 \subseteq L((t)).
\]
In particular, $K_0=K(f)$, and $K_b\subseteq K_r$
whenever $0\le b\le r$.
We prove by induction on $r$ that
\[
 \partial_t^{(r)}(f^{-1})\in K_r.
\]
For $r=0$, this follows from $f^{-1}\in K(f)=K_0$.
Now let $r\ge1$, and assume that
\[
 \partial_t^{(b)}(f^{-1})\in K_b
 \qquad(0\le b<r).
\]
For each $a$ with $1\le a\le r$, we have
$\partial_t^{(a)}f\in K_r$ and, by the induction hypothesis,
\[
 \partial_t^{(r-a)}(f^{-1})
 \in K_{r-a}\subseteq K_r.
\]
Also, $f^{-1}\in K_0\subseteq K_r$.
The recurrence therefore implies that
$\partial_t^{(r)}(f^{-1})\in K_r$, completing the induction.

It follows that, for every $r\ge0$,
\[
 K\bigl(
   \partial_t^{(i)}(f^{-1}) \mid 0\le i\le r
 \bigr)
 \subseteq
 K\bigl(
   \partial_t^{(i)}f \mid 0\le i\le r
 \bigr).
\]
The same inclusion applies with $f^{-1}$ in place of $f$,
since $f^{-1}$ is a nonzero element of $L((t))$.
Using $(f^{-1})^{-1}=f$, we obtain the reverse inclusion.
Consequently,
\[
 K\bigl(
   \partial_t^{(i)}f \mid 0\le i\le r
 \bigr)
 =
 K\bigl(
   \partial_t^{(i)}(f^{-1}) \mid 0\le i\le r
 \bigr),
\]
as claimed.
\end{proof}

In the following, the notation $[X^d]S(X)$ means the coefficient of $X^d$ in the formal power series $S(X)$. 
\begin{lem}\label{lem:triangular logarithmic derivatives}
Let $K$ be a field of characteristic $p$, and suppose that
$x_{j,r}$, for $1\le j\le h$ and $0\le r\le n$, are algebraically independent over $K$.  Set
\[
 F_j(X)=\sum_{r=0}^{n}x_{j,r}X^r,
 \qquad
 y_{j,r-1}=[X^{r-1}]\frac{F_j'(X)}{F_j(X)}\quad(1\le r\le n).
\]
Then the set
\[
 \{x_{j,0} \mid 1\le j\le h\}
 \ \cup\ 
 \{y_{j,r-1} \mid 1\le j\le h,\ 1\le r\le n,\ p\nmid r\}
\]
is algebraically independent over $K$.
\end{lem}
\begin{proof}
 Here $x_{j,0}\ne0$, so $F_j(X)$
is invertible in $K(x_{j,r} \mid 1\leq j\leq h, 0\leq r\leq n)[[X]]$.  

Fix $j$ and write
\[
 F_j(X)^{-1}=\sum_{v\ge0}c_{j,v}X^v.
\]
Comparing coefficients in $F_jF_j^{-1}=1$ gives
\[
 c_{j,0}=x_{j,0}^{-1},\qquad
 c_{j,v}=-x_{j,0}^{-1}
        \sum_{a=1}^{\min(v,n)}x_{j,a}c_{j,v-a}\quad(v\ge1).
\]
In particular, for $v\le n$, the coefficient $c_{j,v}$ is a rational
function of $x_{j,0},\ldots,x_{j,v}$.  Since
$F_j'(X)=\sum_{a=1}^{n}a x_{j,a}X^{a-1}$, we have
\begin{align*}
 y_{j,r-1}
 &=[X^{r-1}]\left(\sum_{a=1}^{n}a x_{j,a}X^{a-1}\right)
                     \left(\sum_{v\ge0}c_{j,v}X^v\right)=\sum_{a=1}^{r}a x_{j,a}c_{j,r-a}\\
 &=\frac{r x_{j,r}}{x_{j,0}}
       +\sum_{a=1}^{r-1}a x_{j,a}c_{j,r-a}.
\end{align*}
Every coefficient in the final sum depends only on
$x_{j,0},\ldots,x_{j,r-1}$. Thus
\begin{equation}\label{eq:triangular logarithmic coordinates}
 y_{j,r-1}=\frac{r x_{j,r}}{x_{j,0}}
       +R_{j,r}(x_{j,0},\ldots,x_{j,r-1}),
\end{equation}
where $R_{j,r}$ is a rational function of $x_{j,0},\ldots,x_{j,r-1}$ with coefficients in $K$. For instance,
\[
 y_{j,0}=\frac{x_{j,1}}{x_{j,0}},\qquad
 y_{j,1}=\frac{2x_{j,2}}{x_{j,0}}
                     -\frac{x_{j,1}^2}{x_{j,0}^2}.
\]

Let $E=K(x_{j,r} \mid 1\leq j\leq h, 0\leq r\leq n)$ 
and set
\begin{align*}
 E'=K\bigl(&x_{j,0},\ x_{j,{r_1}},\ y_{j,r_2-1}\  \mid 1\le r_1, r_2 \le n\ \text{with $p\mid r_1$ and $p\nmid r_2$}, 1\le j\le h\bigr).
\end{align*}
The formula \eqref{eq:triangular logarithmic coordinates} shows that
$E'\subseteq E$. To prove the opposite inclusion, proceed by induction on $r$.  The variables $x_{j,0}$ and $y_{j,0}$ $(1\leq j\leq h)$ lie in $E'$ by definition.
Assume that all $x_{j,a}$ with $a<r$ have been recovered in $E'$.
If $p\mid r$, then $x_{j,r}$ is already a listed generator of $E'$.
If $p\nmid r$, $r$ is nonzero in $K$, and
\[
 x_{j,r}=\frac{x_{j,0}}{r}
       \bigl(y_{j,r-1}-R_{j,r}(x_{j,0},\ldots,x_{j,r-1})\bigr)
       \in E'.
\]
This completes the induction and proves $E=E'$.

By the assumed algebraic independence of the $x_{j,r}$, $\trdeg_K E=h(n+1)$.
The displayed generating family for $E'$ consists of
\[
 h+h\lfloor n/p\rfloor+h(n-\lfloor n/p\rfloor)=h(n+1)
\]
elements.  A family of exactly $h(n+1)$ generators of a field of
that transcendence degree is algebraically independent.
Every subset of this family is also algebraically independent and therefore removing the auxiliary generators $x_{j,r}$ with $p\mid r$ proves the lemma.  
\end{proof}

\subsection{Algebraic independence of Pellarin type polygamma values}
The result of \cite[Section 3]{HM26} gives, for every $l\ge1$ and $n\ge0$,
\begin{equation}\label{eq:HM omega twists}
 \trdeg_{\overline k}\overline k
 \left(\left.\partial_t^{(r)}(\Omega_l^{(-a)})\right|_{t=\theta}\ \mid\ 0\le a<l,\ 0\le r\le n\right)=l(n+1).
\end{equation}
The following consequence concerns different levels rather than twists
of a single level.
\begin{thm}\label{Thm:alg ind omega l}
For $\ell\ge1$ and $n\ge0$,
\[
 \trdeg_{\overline k}\overline k
 \left(\left.\partial_t^{(r)}\Omega_j\right|_{t=\theta}
          \ \mid\ 1\le j\le\ell,\ 0\le r\le n\right)=\ell(n+1).
\]
\end{thm}
\begin{proof}
Set $L=\operatorname{lcm}(1,\ldots,\ell)$ and, for $1\le a\le L$, define
\[
 H_a(t)=\prod_{v\ge0}
       \left(1-\frac{t}{\theta^{q^{a+vL}}}\right).
\]
Write $c_L=(-\theta)^{-q^L/(q^L-1)}$, with the root fixed in
\eqref{definition:Omega_l}.  Directly twisting that product gives
\begin{align*}
 \Omega_L^{(-(L-a))}(t)
 &=c_L^{q^{-(L-a)}}
       \prod_{i\ge1}
       \left(1-\frac{t}{\theta^{q^{Li-(L-a)}}}\right)\\
 &=c_L^{q^{-(L-a)}}H_a(t).
\end{align*}
Thus $H_a$ differs from this twist by a nonzero {factor in}
$\overline k$, independent of $t$.  As $a$ runs from $1$ to $L$,
the twists run through $0,-1,\ldots,-(L-1)$ exactly once.
The equation \eqref{eq:HM omega twists} therefore says that the
$L(n+1)$ elements
\[
 h_{a,r}:=\left.\partial_t^{(r)}H_a(t)\right|_{t=\theta}
       \quad(1\le a\le L,\ 0\le r\le n)
\]
are algebraically independent over $\overline k$.

For $1\le j\le\ell$, set
\begin{align}\label{eqn:product expression of P_j(t)}
 P_j(t)=\Gamma_{P,j}(t)^{-1}
       =\prod_{i\ge1}\left(1-\frac{t}{\theta^{q^{ji}}}\right).
\end{align}
Because $j\mid L$, a positive integer $u=a+vL$ is divisible by $j$ exactly when its representative $a\in\{1,\ldots,L\}$ is divisible by $j$.  Partitioning the product by these representatives yields
\begin{align}\label{eqn:partition of P_j(t)}
     P_j(t)=\prod_{\substack{1\le a\le L\\j\mid a}}H_a(t).
\end{align}
Let $p_{j,r}=\partial_t^{(r)}P_j|_{t=\theta}$.
The generalized Leibniz rule shows that every $p_{j,r}$ with $r\le n$ is a polynomial in the $h_{a,b}$ with $b\le r$.  In particular,
\begin{align*}
 E'&:=\overline k(p_{j,r},h_{a,r} \mid
            1\le j\le\ell,\ \ell<a\le L,\ 0\le r\le n)\\
 &\subseteq E:=\overline k(h_{a,r} \mid 1\le a\le L,\ 0\le r\le n).
\end{align*}

We establish the opposite inclusion by descending induction on $j$.
Retain all coefficients of the $H_a$ with $a>\ell$.
The equation \eqref{eqn:partition of P_j(t)} {can be rewritten as follows:}
\begin{align}\label{eqn:H_j(t) and P_j(t)}
 H_j(t)=P_j(t)
       \left(\prod_{\substack{j<a\le L\\j\mid a}}H_a(t)\right)^{-1}.
\end{align}


We prove by descending induction on $j$ that
\[
 h_{j,r}\in E'
 \qquad(1\le j\le\ell,\ 0\le r\le n).
\]
By the definition of $E'$, we already have
\[
 h_{a,r}\in E'
 \qquad(\ell<a\le L,\ 0\le r\le n).
\]

Fix $j$ with $1\le j\le\ell$, and assume that
\[
 h_{a,r}\in E'
 \qquad(j<a\le L,\ 0\le r\le n).
\]
For $j=\ell$, this assumption holds by the definition of $E'$.
Expand the denominator in
\eqref{eqn:H_j(t) and P_j(t)} at $t=\theta$:
\[
 \prod_{\substack{j<a\le L\\j\mid a}}H_a(\theta+X)
 \equiv \sum_{r=0}^{n}q_{j,r}X^r
 \pmod{X^{n+1}}.
\]
Since \(\mathcal D\) is an algebra homomorphism (see \eqref{defn:operator D}), applying \(\mathcal D\) to the product and then, due to \eqref{defn:hypder as taylor coeff}, evaluating at \(t=\theta\) gives
\[
\sum_{r=0}^{n}q_{j,r}X^r
\equiv
\prod_{\substack{j<a\le L\\j\mid a}}
\left(\sum_{b=0}^{n}h_{a,b}X^b\right)
\pmod{X^{n+1}}.
\]
By the induction hypothesis, the polynomial on the right has coefficients in \(E'\). Comparing coefficients through degree \(n\), we obtain \(q_{j,r}\in E'\) for \(0\le r\le n\).
Moreover,
\[
 q_{j,0}
 =\prod_{\substack{j<a\le L\\j\mid a}}H_a(\theta)
 \ne0.
\]

Write the Taylor expansion of the reciprocal as
\[
 \left(
   \prod_{\substack{j<a\le L\\j\mid a}}H_a(\theta+X)
 \right)^{-1}
 \equiv \sum_{r=0}^{n}b_{j,r}X^r
 \pmod{X^{n+1}}.
\]
Comparing coefficients in the product of these two
expansions gives
\[
 b_{j,0}=q_{j,0}^{-1},\qquad
 b_{j,r}
 =-q_{j,0}^{-1}\sum_{v=1}^{r}q_{j,v}b_{j,r-v}
 \quad(1\le r\le n).
\]
Since $E'$ is a field, induction on $r$ shows that
$b_{j,r}\in E'$ for every $0\le r\le n$.

Now
\[
 P_j(\theta+X)
 \equiv\sum_{r=0}^{n}p_{j,r}X^r
 \pmod{X^{n+1}},
\]
and every $p_{j,r}$ belongs to $E'$ by definition.
Using \eqref{eqn:H_j(t) and P_j(t)} and comparing
the coefficients of $X^r$, we obtain
\[
 h_{j,r}
 =\sum_{u=0}^{r}p_{j,u}b_{j,r-u}
 \in E'
 \qquad(0\le r\le n).
\]
This proves the induction step.

Proceeding from $j=\ell$ down to $j=1$, we conclude that
\[
 h_{a,r}\in E'
 \qquad(1\le a\le L,\ 0\le r\le n).
\]
Thus every generator of $E$ belongs to $E'$, so
$E\subseteq E'$.
Together with the previously established inclusion
$E'\subseteq E$, this proves $E=E'$.

There are exactly
$\ell(n+1)+(L-\ell)(n+1)=L(n+1)$ displayed generators of $E'$.
Since $\trdeg_{\overline k}E=L(n+1)$, these generators are
algebraically independent.  In particular, the $\ell(n+1)$
coefficients $p_{j,r}$ are algebraically independent.
Finally, \eqref{definition:Omega_l} gives
\[
 \Omega_j(t)=(-\theta)^{-q^j/(q^j-1)}P_j(t).
\]
Multiplication of each Taylor coefficient by $(-\theta)^{-q^j/(q^j-1)}\in \ol{k}^{\times}$
preserves algebraic independence. The claimed
transcendence degree is thus $\ell(n+1)$.
\end{proof}

\begin{thm}\label{thm:pellarin independence}
For $\ell\ge1$ and $n\ge0$, the set
\[
 \{\Gamma_{P,j}(\theta)\ \mid\ 1\le j\le\ell \}
 \ \cup\ 
 \{\psi_{P,j}^{r-1}(\theta)\ \mid\ 1\le r\le n,\ p\nmid r,\ 1\le j\le\ell \}
\]
is algebraically independent over $\overline k$.
{The field it generates} has transcendence degree
$\ell(n-\lfloor n/p\rfloor+1)$.
\end{thm}
\begin{proof}
Put $c_j=(-\theta)^{-q^j/(q^j-1)}$.
The identity $\Omega_j=c_j\Gamma_{P,j}^{-1}$ gives
$\Gamma_{P,j}=c_j\Omega_j^{-1}$, where $c_j\in\overline k^\times$
is independent of $t$.  None of these functions has a zero or
pole at $t=\theta$. Thus Lemma~\ref{lem:hyp der of inv Pellarin gamma},
applied to their Taylor expansions at $\theta$, yields
\begin{align*}
 &\overline k\left(
     \left.\partial_t^{(r)}\Gamma_{P,j}\right|_{t=\theta}
                 \ \mid\ 1\le j\le\ell,\ 0\le r\le n\right)\\
 &\qquad=\overline k\left(
     \left.\partial_t^{(r)}\Omega_j\right|_{t=\theta}
                 \ \mid\ 1\le j\le\ell,\ 0\le r\le n\right).
\end{align*}
By Theorem~\ref{Thm:alg ind omega l}, the field on the right has
transcendence degree $\ell(n+1)$.  The left-hand side has exactly
$\ell(n+1)$ listed generators, so all of them are algebraically
independent.  Denote them by
\[
 x_{j,r}=\left.\partial_t^{(r)}\Gamma_{P,j}(t)\right|_{t=\theta}.
\]

To identify the logarithmic coordinates in
Lemma~\ref{lem:triangular logarithmic derivatives}, write
\[
 \Gamma_{P,j}(\theta+X)
       =\sum_{r=0}^{n}x_{j,r}X^r+O(X^{n+1})=:F_j(X)+O(X^{n+1}).
\]

Since
$\frac{d}{dX}\mathcal D(f)=\mathcal D(\partial_t f)$,
the Taylor expansion above gives
\[
 (\partial_t\Gamma_{P,j})(\theta+X)
 \equiv F_j'(X)\pmod{X^n}.
\]
Moreover, $F_j(0)=\Gamma_{P,j}(\theta)\ne0$, so
\[
 \Gamma_{P,j}(\theta+X)^{-1}
 \equiv F_j(X)^{-1}\pmod{X^{n+1}}.
\]
Multiplying these congruences and using the multiplicativity
of $\mathcal D$, we obtain
\[
 \frac{F_j'(X)}{F_j(X)}
 \equiv
 \left.
 \mathcal D\left(
   \frac{\partial_t\Gamma_{P,j}}{\Gamma_{P,j}}
 \right)\right|_{t=\theta}
 =\psi_{P,j}(\theta+X)
 \pmod{X^n}.
\]

For $1\le r\le n$, the coefficient of $X^{r-1}$ is therefore
\[
 y_{j,r-1}=\left.\partial_t^{(r-1)}\psi_{P,j}(t)\right|_{t=\theta}
          =\psi_{P,j}^{r-1}(\theta).
\]
Lemma \ref{lem:triangular logarithmic derivatives} now proves the algebraic independence of the stated
gamma values and the polygamma values with $p\nmid r$.
Among $1, 2, \ldots, n$ there are exactly $\lfloor n/p\rfloor$
multiples of $p$.  The number of independent elements is consequently
\[
 \ell+\ell(n-\lfloor n/p\rfloor)
       =\ell(n-\lfloor n/p\rfloor+1).
\]
{The field they generate} has this transcendence degree.  
\end{proof}

\begin{cor}\label{cor:alg ind kzv}
For $n\ge1$,
\[
 \trdeg_{\overline k}\overline k
  (\widetilde\pi,\zeta_K(1),\ldots,\zeta_K(n))
       =n-\lfloor n/p\rfloor+1.
\]
More precisely, $\widetilde\pi$ and the $\zeta_K(r)$ with
$1\le r\le n$, $p\nmid r$, are algebraically independent.
\end{cor}
\begin{proof}
For $\ell=1$, Theorem~\ref{thm:pellarin independence} says that
\[
 \Gamma_P(\theta),\qquad
 \psi_P^{r-1}(\theta)\quad(1\le r\le n,\ p\nmid r)
\]
are algebraically independent over $\overline k$.
The defining series gives
\[
 \psi_P^{r-1}(\theta)
       =\sum_{i\ge1}(\theta^{q^i}-\theta)^{-r}=\zeta_K(r).
\]
Also, \eqref{definition:Omega_l} for $l=1$ and
$\Omega(\theta)^{-1}=\widetilde\pi$ imply
\[
 \Gamma_P(\theta)=(-\theta)^{-q/(q-1)}\widetilde\pi.
\]
The multiplying constant is nonzero and algebraic over $k$,
so replacing $\Gamma_P(\theta)$ by $\widetilde\pi$ preserves algebraic independence.


The Kochubei zeta values whose indices are divisible by $p$ add no transcendence degree. {Indeed, we have} the following Frobenius $p$th power relation:
\[
 \zeta_K(r)^p
 =\left(\sum_{i\ge1}\frac{1}{[i]^{r}}\right)^p
 =\sum_{i\ge1}\frac{1}{[i]^{pr}}=\zeta_K(pr).
\]
For any $1\le s\le n$, write $s=p^a b$ with $p\nmid b$.
Iterating this relation gives $\zeta_K(s)=\zeta_K(b)^{p^a}$,
where $b\le n$. Thus
\[
 \overline k(\widetilde\pi,\zeta_K(1),\ldots,\zeta_K(n))
 =\overline k(\widetilde\pi,\zeta_K(b):1\le b\le n,\ p\nmid b).
\]
The field on the right is generated by
$1+n-\lfloor n/p\rfloor$ algebraically independent elements, which proves this corollary.
\end{proof}

\begin{rem}
For Thakur's first analogue of {hypergeometric functions}, one has
(cf.\ \cite{T95,H25})
\[
 {}_{n+1}F_n(1,\ldots,1;2,\ldots,2)(1)^q=\zeta_K(n).
\]
Thus Corollary \ref{cor:alg ind kzv} also shows that
{the values} ${}_{n+1}F_n(1,\ldots,1;2,\ldots,2)(1)$ ($n\ge1$ with $p\nmid n${)} are algebraically independent over $\overline k$.
\end{rem}

\subsection{Algebraic independence of Carlitz--Goss type polygamma values}
For a fixed $l\ge1$ and an integer
$c=\sum_{j=0}^{l-1}c_jq^j$ with $0\le c\le q^l-1$ and $0\le c_j\le q-1$,
the base-$q$ expansion of $c/(1-q^l)$ is purely periodic.  Hence
\begin{align}
 \Gamma_{CG}\left(1+\frac{c}{1-q^l}\right)
 &=\prod_{j=0}^{l-1}\Gamma_{CG}
     \left(1+\frac{q^j}{1-q^l}\right)^{c_j},
       \label{eqn:decomposition of CG gamma}\\
 \mathcal G\left(1+\frac{c}{1-q^l},t\right)
 &=\prod_{j=0}^{l-1}\mathcal G
     \left(1+\frac{q^j}{1-q^l},t\right)^{c_j}.
       \label{eqn:decomposition of deform of CG gamma}
\end{align}
Taking the logarithmic derivative and then the $m$th {hyperderivative gives}
\begin{align}
 \psi_{CG}^m\left(1+\frac{c}{1-q^l},t\right)
 &=\sum_{j=0}^{l-1}c_j\psi_{CG}^m
     \left(1+\frac{q^j}{1-q^l},t\right),
       \label{eqn:decomposition of CG polygamma}\\
 \psi_a^m\left(1+\frac{c}{1-q^l}\right)
 &=\sum_{j=0}^{l-1}c_j\psi_a^m
     \left(1+\frac{q^j}{1-q^l}\right).
       \label{eqn:decomposition of arithmetic polygamma}
\end{align}

Then we have the decomposition of $\psi_{CG}^m(1+r,t)$, $\psi_{a}^m(1+r)$ below. Fix $m\ge0$. For each $r\in\mathbb Q\cap\mathbb Z_p$, there exist an integer
$l\ge1$, coefficients $b_{r,j}\in\mathbb F_p$ for $0\le j<l$,
and correction terms $A_r(t)\in k(t)$ and $B_r\in k$ such that
\begin{align*}
 \psi_{CG}^m(1+r,t)
 &=A_r(t)+\sum_{j=0}^{l-1}b_{r,j}
   \psi_{CG}^m\left(1+\frac{q^j}{1-q^l},t\right),\\
 \psi_a^m(1+r)
 &=B_r+\sum_{j=0}^{l-1}b_{r,j}
   \psi_a^m\left(1+\frac{q^j}{1-q^l}\right).
\end{align*}

Every $r\in\mathbb Q\cap\mathbb Z_p$ is an integral
translate of $c/(1-q^l)$ for some $l\ge1$ and
$0\le c\le q^l-1$.
Thus combining the translation formula \eqref{eq:translation CG poly} with
\eqref{eqn:decomposition of CG polygamma} 
(resp. \eqref{eq:translation arith poly} with \eqref{eqn:decomposition of arithmetic polygamma})
gives the decompositions above.
The correction terms belong to $k(t)$ and $k$,
respectively; those in $k(t)$ are regular at
$t=\theta$ and take values in $k$ there.

In the rest of this subsection and subsection \ref{subsec:Algebraic independence of arithmetic polygamma values}, we prove that the values $\psi_{CG}^m\left(1+\frac{q^j}{1-q^l},\theta\right)\quad (l>j\geq 0)$ (resp. $\psi_a^m\left(1+\frac{q^j}{1-q^l}\right) \quad (l>j\geq 0)$) with $p\nmid m+1$ are algebraically independent.



\begin{thm}[{\cite[Section 3, equation (11)]{HM26}}]\label{ThmonGamma}
For $l\ge1$ and $n\ge0$, put $s_j=q^j/(1-q^l)$ for $0\le j<l$.
Then
\[
 \trdeg_{\overline k}\overline k
  \left(\left.\partial_t^{(r)}\mathcal G(1+s_j,t)\right|_{t=\theta}\mid 0\le j<l,\ 0\le r\le n\right)=l(n+1).
\]
\end{thm}

\begin{thm}\label{theorem:trdeg of cg polygamma and hyptran}
For $l\ge1$ and $n\ge0$, with $s_j=q^j/(1-q^l)$, the set
\begin{align}\label{stated set}
 \{\mathcal G(1+s_j,\theta) \mid 0\le j<l\}
 \ \cup\ 
 \{\psi_{CG}^{r-1}(1+s_j,\theta) \mid 1\le r\le n,\ p\nmid r,\ 0\le j<l\}
\end{align}
is an algebraically independent set over $\overline k$. Consequently, if $E_{CG}(n,l)$ denotes {the field it generates}, then
\begin{align}\label{eqn:trdegree polygamma}
 \trdeg_{\overline k}E_{CG}(n,l)=l(n-\lfloor n/p\rfloor+1).
\end{align}
\end{thm}
\begin{proof}
For $0\le j<l$, put $f_j(t)=\mathcal G(1+s_j,t)$ and
\[
 x_{j,r}=\left.\partial_t^{(r)}f_j(t)\right|_{t=\theta}
       \quad(0\le r\le n).
\]
Theorem~\ref{ThmonGamma} states that the field generated by these
$l(n+1)$ elements has transcendence degree $l(n+1)$.
Consequently these elements themselves are algebraically independent.
In particular, $x_{j,0}=\mathcal G(1+s_j,\theta)\ne0$.

Set $F_j(X)=\sum_{r=0}^{n}x_{j,r}X^r$.
The Taylor identity and the fact that $f_j(\theta)\ne0$ give
\begin{align*}
 f_j(\theta+X)&=F_j(X)+O(X^{n+1}),\\
 \frac{F_j'(X)}{F_j(X)}
 &\equiv\frac{\partial_tf_j(\theta+X)}{f_j(\theta+X)}
   =\psi_{CG}(1+s_j,\theta+X)\pmod{X^n}.
\end{align*}
For $1\le r\le n$, taking the coefficient of $X^{r-1}$ shows that
\[
 y_{j,r-1}:=[X^{r-1}]\frac{F_j'(X)}{F_j(X)}
       =\psi_{CG}^{r-1}(1+s_j,\theta).
\]
We may now apply Lemma~\ref{lem:triangular logarithmic derivatives}
with $K=\overline k$ and $h=l$ (reindexing $j$ if desired).
It proves that the $x_{j,0}$ and the $y_{j,r-1}$ with $p\nmid r$
are algebraically independent.  These are exactly the elements
listed in the theorem.  

The stated set \eqref{stated set} consists of $l$ gamma values and
$l(n-\lfloor n/p\rfloor)$ polygamma values.
Since these values are algebraically independent over $\overline{k}$, the field they generate over $\overline{k}$ has transcendence degree $l(n-\lfloor n/p\rfloor+1)$.

\end{proof}
In the Carlitz-Goss polygamma case, the algebraic independence result (the equation \eqref{eqn:trdegree polygamma}) {enables} us to show the following result for Kochubei polylogarithms:
\begin{cor}\label{cor:kochubei polylog theta independence}
The elements
\[
 \widetilde\pi,\quad \Li_{K,n}(\theta)\quad(n\ge2,\ p\nmid n)
\]
are algebraically independent over $\overline k$.
\end{cor}

\subsection{Algebraic independence of arithmetic polygamma values}\label{subsec:Algebraic independence of arithmetic polygamma values}
By using Theorem \ref{theorem:trdeg of cg polygamma and hyptran} and Proposition \ref{prop:arithmetic explicit}, we can derive the following algebraic independence among arithmetic polygamma values:
\begin{cor}\label{cor:arithmetic independence}
For $l\ge1$ and $n\ge0$, with $s_j=q^j/(1-q^l)$, the set
\[
 \{\Gamma_{CG}(1+s_j)\mid 0\le j<l\}
 \ \cup\ 
 \{\psi_a^{r-1}(1+s_j)\mid 1\le r\le n,\ p\nmid r,\ 0\le j<l\}
\]
is algebraically independent over $\overline k$.
Moreover, the field 
$$
E_a(n,l)=\ol{k}(\Gamma_{CG}(1+s_j), \psi_a^{r-1}(1+s_j)\mid 1\le r\le n,\ p\nmid r,\ 0\le j<l)
$$ 
satisfies
\begin{equation}\label{proof;arithmetic theorem of equality of fields;goal}
 E_a(n,l)=E_{CG}(n,l),\qquad
 \trdeg_{\overline k}E_a(n,l)=l(n-\lfloor n/p\rfloor+1).
\end{equation}
\end{cor}
\begin{proof}
First, specialization of the defining product gives
\begin{align}\label{eqn:two gamma}
 \Gamma_{CG}(1+s_j)=\mathcal G(1+s_j,\theta)
       \quad(0\le j<l).
\end{align}
For a fixed $m\ge0$, Proposition \ref{prop:arithmetic explicit} and the series for $\psi_{CG}^m$ give
\[
 \psi_a^m(1+s_j)=\psi_{CG}^m(1+s_j,\theta)+c_{j,m},
\]
where, writing the base-$q$ digits of $s_j$ as $s_{j,i}$,
\[
 c_{j,m}=\sum_{\substack{i\ge1\\q^i\le m}}s_{j,i}
    \sum_{b=1}^{\lfloor m/q^i\rfloor}
      (-1)^{b+1}\binom{m-(q^i-1)b}{b}
                    [i]^{-m-1+(q^i-1)b}\in k.
\]
Only finitely many $i$ occur, and each displayed summand lies in $k$; this proves the last inclusion explicitly.
Thus every generator of $E_a(n,l)$ lies in $E_{CG}(n,l)$.
Conversely,
\[
 \psi_{CG}^m(1+s_j,\theta)=\psi_a^m(1+s_j)-c_{j,m},
\]
so every generator of $E_{CG}(n,l)$ lies in $E_a(n,l)$.

Since we have \eqref{eqn:two gamma} and the corresponding polygamma values differ by elements of $k\subseteq\overline{k}$, we obtain 
$E_a(n,l)=E_{CG}(n,l)$.
Since $c_{j,m}\in k\subseteq\overline{k}$, adding these
constants preserves algebraic independence over
$\overline{k}$, so the assertion follows from
Theorem~\ref{theorem:trdeg of cg polygamma and hyptran}.
\end{proof}
For a fixed $m\ge0$ with $p\nmid(m+1)$ and fixed $l$, the values
\[
 \psi_a^m\left(1+\frac{q^j}{1-q^l}\right)\quad(0\le j<l)
\]
are algebraically independent.  Since $l$ is arbitrary, this implies
\[
 \trdeg_{\overline k}\overline k
       (\psi_a^m(1+r)\mid r\in\mathbb Q\cap\mathbb Z_p)=\infty.
\]
\section{Appendix}

In this section, we describe the dimension of {the} $t$-motivic Galois group associated to the Anderson $t$-motive {considered} in Section \ref{section:t-motivic int}, by using Papanikolas' theory {developed} in \cite{P08}.
\subsection{$t$-motivic Galois groups}
We denote {by} $\overline{k}(t)[\sigma, \sigma^{-1}]$ the noncommutative $\overline{k}(t)$-algebra generated by $\sigma$ and $\sigma^{-1}$, which is subject to the following relation:
\[
 \sigma f=f^{(-1)}\sigma, \quad f\in\overline{k}(t).
\]

\begin{defn}[{\cite[\S 3.2.1]{P08}}]\label{defmotive}
A pre-$t$-motive is a left $\overline{k}(t)[\sigma, \sigma^{-1}]$-module that is finite-dimensional over $\overline{k}(t)$.
\end{defn}

For a pre-$t$-motive $P$, we set
$
P^{\text{B}}:=\{a \in \mathbb{L}\otimes_{\overline{k}(t)}P \mid \sigma(a)=a \}
$
where the $\sigma $-action on $\mathbb{L}\otimes_{\overline{k}(t)}P$ is given by $\sigma(f\otimes m):=f^{(-1)}\otimes \sigma m$ for $f \in \mathbb{L}$ and $m \in P$, following \cite{P08}.
We can show that $P^{\text{B}}$ is an $\mathbb{F}_{q}(t)$-vector space and call it the \textit{Betti realization} of $P$.
We say that $P$ is \textit{rigid analytically trivial} if the natural map
\begin{equation}
\mathbb{L}\otimes_{\mathbb{F}_{q}(t)}P^{\text{B}} \rightarrow \mathbb{L}\otimes_{\overline{k}(t)}P
\end{equation}
is an isomorphism of $\mathbb{L}$-vector spaces.
Papanikolas obtained the following criterion for the rigid analytic triviality of pre-$t$-motives; see also \cite{A86}.

\begin{prop}[{\cite[Theorem 3.3.9]{P08}}]\label{prop:rat appendix}
Let $P$ be a pre-$t$-motive of dimension $d$ over $\overline{k}(t)$ defined by $\Phi \in \operatorname{GL}_d(\overline{k}(t))$. For $P$ to be rigid analytically trivial, it is necessary and sufficient that there exists a matrix $\Psi \in { \rm GL}_d (\mathbb{L})$ such that $\Psi^{(-1)}=\Phi \Psi$.
\end{prop}

Papanikolas' theory (\cite{P08}) enables us to study the transcendence of periods of rigid analytically trivial pre-$t$-motives via Tannakian duality.
Papanikolas proved that rigid analytically trivial pre-$t$-motives form a neutral Tannakian category over $\mathbb{F}_q(t)$ (for the definition of neutral Tannakian categories, {see} \cite{DM82}).

\begin{thm}[{\cite[Theorem 3.3.15]{P08}}]
The category $\mathcal{R}$ of all rigid analytically trivial pre-$t$-motives forms a neutral Tannakian category over $\mathbb{F}_{q}(t)$ with the fibre functor $P\mapsto P^{\text{B}}$.
\end{thm}

For a rigid analytically trivial pre-$t$-motive $P$, we denote by $\langle P \rangle $ the Tannakian subcategory generated by $P$ in this paper. By Tannakian duality, there exists an algebraic group {$\Gamma_P$} {such that} the category $\operatorname{Rep}_{\mathbb{F}_{q}(t)}(\Gamma_P)$ of finite-dimensional linear representations over $\mathbb{F}_{q}(t)$ is equivalent to $\langle P \rangle $.
We call the algebraic group $\Gamma_P$ the \textit{$t$-motivic Galois group} of $P$.

Suppose that matrices $\Phi\in \operatorname{GL}_d(\overline{k}(t))$ and $\Psi\in \operatorname{GL}_d(\mathbb{L})$ for which $\Psi^{(-1)}=\Phi \Psi$ are given. Then, we set $\Psi_1:=(\Psi_{ij}\otimes1) \in \operatorname{GL}_d(\mathbb{L}\otimes_{\overline{k}(t)}\mathbb{L})$, $\Psi_2:=(1\otimes\Psi_{ij})\in \operatorname{GL}_d(\mathbb{L}\otimes_{\overline{k}(t)}\mathbb{L})$, and $\tilde{\Psi}:=\Psi_1^{-1}\Psi_2$. Let us consider  
\begin{equation}
    \Gamma_{\Psi}:=\operatorname{Spec}\mathbb F_q(t)[\tilde\Psi_{ij},1/\det\tilde\Psi]\label{GammaPsi},
\end{equation}
which is {an algebraic subvariety} of $\operatorname{GL}_{d/\mathbb{F}_{q}(t)}$ over $\mathbb{F}_{q}(t)$, namely, the smallest closed subscheme of $\operatorname{GL}_{d/\mathbb{F}_q(t)}$ {that has} $\tilde{\Psi}$ as {an} $\mathbb{L}\otimes_{\overline{k}(t)} \mathbb{L}$-valued point. 
 We can use this variety to explicitly determine the $t$-motivic  Galois group $\Gamma_P$ in the case where $\Psi$ is a rigid analytic trivialization of a pre-$t$-motive $P$. 
The following theorem is Chang's refinement of {Papanikolas' theorem} (see \cite{C09} and \cite{P08}). It states that the variety $\Gamma_{\Psi}$ is isomorphic to the $t$-motivic Galois group of a pre-$t$-motive $P$ if $\Psi$ is a rigid analytic trivialization of $\Phi$ defining $P$, and {relates this group to} transcendence theory.

\begin{thm}[{\cite[Theorem 4.3.1, Theorem 4.5.10]{P08}, \cite[Theorem 1.2]{C09}}]\label{RefinedPapanikolasThm}
 Let $\Psi$ be a rigid analytic trivialization of a pre-$t$-motive $P$, which is defined by $\Phi$. 
The scheme $\Gamma_\Psi$ is a closed algebraic subgroup of
$\GL_{d/\mathbb F_q(t)}$, isomorphic to $\Gamma_P$ over $\mathbb F_q(t)$.
It has the following properties:
\begin{enumerate}
    \item[(i)] $\Gamma_\Psi$ is smooth over $\mathbb F_q(t)$ and geometrically connected,
    \item [(ii)] $\dim\Gamma_{\Psi}=\trdeg_{\overline{k}(t)} \overline{k}(t)(\Psi)$.
\end{enumerate}
Moreover, if $\Phi\in\Mat_d(\overline k[t])$,
$\det\Phi(0)\ne0$, $\det\Phi(\theta^{q^{-i}})\ne0$ for all $i\ge1$,
and $\Psi\in\Mat_d(\mathbb T)\cap\GL_d(\mathbb L)$, then:
\begin{enumerate}    
    \item [(iii)] $\trdeg_{\overline{k}(t)} \overline{k}(t)(\Psi)=\trdeg_{\overline{k}} \overline{k}(\Psi|_{t=\theta})$.
\end{enumerate}
\end{thm}

We can apply the preceding theorem to the case of Anderson
$t$-motives. We first recall the notion of a rigid analytically trivial Anderson $t$-motive.
For an Anderson $t$-motive $M$, we equip
$\mathbb T\otimes_{\overline{k}[t]}M$
with the $\sigma$-action
\[
\sigma(f\otimes m):=f^{(-1)}\otimes\sigma m
\]
and define its {\it Betti realization} by
\[
M^{\mathrm B}
:=\{a\in\mathbb T\otimes_{\overline{k}[t]}M \mid \sigma(a)=a  \}.
\]
We note that $M^{\mathrm B}$ is an $\mathbb F_q[t]$-module.
Following \cite[Section 3.4.6]{P08}, we say that
$M$ is \textit{rigid analytically trivial}
if the natural map
\[
\mathbb T\otimes_{\mathbb F_q[t]}M^{\mathrm B}
\longrightarrow
\mathbb T\otimes_{\overline{k}[t]}M,
\qquad
f\otimes v\longmapsto fv,
\]
is an isomorphism of $\mathbb T$-modules.

The following proposition gives a criterion for
rigid analytic triviality:
\begin{prop}[{\cite[Proposition 3.4.7]{P08}}]\label{prop:integral triviality}
Let $M$ be an Anderson $t$-motive of rank $d$
over $\overline{k}[t]$.
Choose a $\overline{k}[t]$-basis
$\mathbf m=(m_1,\ldots,m_d)^{\mathsf T}$ of $M$,
and let $\Phi\in\operatorname{Mat}_d(\overline{k}[t])$
be the matrix determined by
\[
\sigma\mathbf m=\Phi\mathbf m.
\]
Then $M$ is
rigid analytically trivial if and only if there exists
a matrix $\Psi\in\operatorname{GL}_d(\mathbb T)$ satisfying
\[
\Psi^{(-1)}=\Phi\Psi.
\]
\end{prop}

Let $M$ be a rigid analytically trivial Anderson $t$-motive
of rank $d$ over $\overline{k}[t]$, and let
\[
P_{M}:=
\overline{k}(t)\otimes_{\overline{k}[t]}M
\]
be its associated pre-$t$-motive, with the $\sigma$-action
given by
\[
\sigma(f\otimes m)=f^{(-1)}\otimes\sigma m.
\]
By \cite[Proposition 3.4.7]{P08}, $P_{M}$ is rigid
analytically trivial.
We define the $t$-motivic Galois group of $M$ by
\[
\Gamma_{M}:=\Gamma_{P_{M}}.
\]

Choose a $\overline{k}[t]$-basis of $M$, and let
$\Phi\in\operatorname{Mat}_d(\overline{k}[t])$
represent the $\sigma$-action with respect to this basis.
Then
\[
\det\Phi=c(t-\theta)^s
\]
for some $c\in\overline{k}^{\times}$ and $s\geq0$.
Moreover, by \cite[Propositions 3.4.7 and 5.1.3]{P08},
we may choose a rigid analytic trivialization
\[
\Psi\in\operatorname{GL}_d(\mathbb T)
       \cap\operatorname{Mat}_d(\mathbb E).
\]
Since
\[
\det\Phi(0)\neq0,
\qquad
\det\Phi\bigl(\theta^{q^{-i}}\bigr)\neq0
\quad(i\geq1),
\]
Theorem~\ref{RefinedPapanikolasThm} yields
\[
\dim\Gamma_{M}
=
\trdeg_{\overline{k}(t)}
\overline{k}(t)(\Psi)
=
\trdeg_{\overline{k}}
\overline{k}\bigl(\Psi(\theta)\bigr).
\]

Applying this result to the Anderson $t$-motives for Pellarin type polygamma values in Section \ref{t-motivic int pellarin gamma}, we obtain the following.
\begin{thm}
For $n\ge1$, put $I(n)=\{s:1\le s\le n,\ p\nmid s\}$, and let
\begin{align}\label{eqn:direct sum of zeta t-motive}
 M=\bigoplus_{s\in I(n)}M_{s-1},
\end{align}
where $M_{s-1}$ is the rank-two Anderson $t$-motive defined in Section \ref{t-motivic int pellarin gamma}.
Then
\begin{align}\label{eqn:dimension and dim of galois group of zeta motive}
 \dim\Gamma_M=n-\lfloor n/p\rfloor+1.
\end{align}
\end{thm}
\begin{proof}
For each $s\in I(n)$, the motive $M_{s-1}$ has the trivialization
\[
 \Psi_{s-1}(t)=
 \begin{pmatrix}
  \Omega(t)^s&0\\
  \Omega(t)^s\psi_P^{s-1}(t)&\Omega(t)^s
 \end{pmatrix}.
\]
A trivialization of the direct sum is the block-diagonal matrix
whose blocks are these $\Psi_{s-1}$.  At $t=\theta$ its blocks become
\[
 \Psi_{s-1}(\theta)=
 \begin{pmatrix}
  \widetilde\pi^{-s}&0\\
  \widetilde\pi^{-s}\zeta_K(s)&\widetilde\pi^{-s}
 \end{pmatrix}.
\]
Let $E$ be the field generated over $\overline k$ by all entries
of this matrix.  The displayed formula immediately gives
\[
 E\subseteq\overline k(\widetilde\pi,\zeta_K(s):s\in I(n)).
\]
For the reverse inclusion, $1\in I(n)$ supplies the nonzero
diagonal entry $\widetilde\pi^{-1}$, so $\widetilde\pi\in E$.
For each $s\in I(n)$, the ratio of the lower-left entry of its
block to the diagonal entry is $\zeta_K(s)$.  Hence all those
zeta values lie in $E$, proving equality of the two fields.

By Corollary~\ref{cor:alg ind kzv}, their common transcendence
degree is $1+|I(n)|=n-\lfloor n/p\rfloor+1$.
The direct sum \eqref{eqn:direct sum of zeta t-motive} is a rigid analytically trivial Anderson $t$-motive, and the preceding application of Theorem~\ref{RefinedPapanikolasThm} identifies the dimension of its $t$-motivic Galois group with this transcendence degree.
This proves the desired equation \eqref{eqn:dimension and dim of galois group of zeta motive}.
\end{proof}

\section*{Acknowledgements}
The author is supported by JSPS KAKENHI Grant Number {JP25K23343}.

\section*{Use of AI}
During the revision of this manuscript, the author used ChatGPT (OpenAI; model: GPT-6.2 Astra) to improve the English, check calculations and mathematical arguments, and assist with drafting and clarifying parts of the proofs. Some suggested revisions and additional explanations were incorporated into the manuscript.

The author independently verified the mathematical content of the incorporated suggestions and takes full responsibility for the results and proofs.

\end{document}